\documentclass[11pt]{article}
\usepackage[a4paper, margin=2.4cm]{geometry}
\pdfoutput=1
\usepackage[english]{babel}
\usepackage{verbatim}
\usepackage{bm, color}

\usepackage{amsmath}
\usepackage{amssymb}
\usepackage{amsfonts}
\usepackage{amsbsy}

\usepackage{graphicx}
\usepackage{graphics}
\usepackage{subfigure}
\usepackage{epsfig}

\usepackage{array}
\usepackage{booktabs}
\usepackage{caption}
\usepackage{tabularx}

\begin{document}

\title{A second order, fully semi-Lagrangian\\  
method for the Navier--Stokes equations}

\author{Elisa Calzola$^{(1)}$ \ \ Elisabetta Carlini$^{(2)}$\\
  Roberto Ferretti$^{(3)}$ Luca Bonaventura$^{(4)}$}

\maketitle

\begin{center}
{\small
$^{(1)}$ 
Dipartimento di Matematica e Informatica\\
\& Center for Modeling, Computing and Statistics (CMCS)\\
Universit\`a di Ferrara\\
Via Nicol\`o Machiavelli 30, 44121 Ferrara, Italy\\
{\tt elisa.calzola@unife.it}
}
\end{center}
\begin{center}
{\small
$^{(2)}$
Dipartimento di Matematica\\
Universit\`a degli Studi Roma Sapienza\\
 P.le Aldo Moro 5,
00185, Roma, Italy\\
{\tt carlini@mat.uniroma1.it}
}
\end{center}

\begin{center}
{\small
$^{(3)}$
Dipartimento di Matematica e Fisica\\
Universit\`a degli Studi Roma Tre\\
 L.go S. Leonardo Murialdo 1,
00146, Roma, Italy\\
{\tt roberto.ferretti@uniroma3.it}
}
\end{center}

\begin{center}
{\small
$^{(4)}$ 
Dipartimento di Matematica\\
Politecnico di Milano \\
Via Bonardi 9, 20133 Milano, Italy\\
{\tt luca.bonaventura@polimi.it}
}
\end{center}

\date{}


\vspace*{0.5cm}


\vspace*{0.5cm}

\abstract{We propose a second order, fully semi-Lagrangian method for  the numerical solution of the  weakly compressible
Navier--Stokes equations, in which both the advection and diffusion terms in the momentum equation are 
approximated in a semi-Lagrangian fashion. This allows to achieve a second order accurate,
 unconditionally stable method which only requires
the solution of a single linear system per time step and avoids the typical splittings of projection methods. A range of numerical experiments are carried out on classical benchmarks. The results obtained  highlight the accuracy and efficiency of the method for  speeds of sound comparable  to that of water. In particular, the method's capability to maintain the same level of accuracy through a wide range of time step values is assessed, which demonstrates its potential for realistic, large scale fluid dynamical computation.} 

\pagebreak

\section{Introduction}
\label{sec:intro}
The Navier--Stokes (NS) equations describe the motion of viscous incompressible fluids and play a key role in a huge number of scientific and engineering applications \cite{temam:2005}. The range of numerical methods proposed to approximate their solutions is extremely wide   and a complete survey of such methods is  an almost impossible task. We refer, among many others, 
to  \cite{quartapelle:2013}, \cite{quarteroni:1994}, for an overview of 
the literature in this field.

Semi-Lagrangian (SL) methods and their variants (modified methods of characteristics, 
Lagrange-Galerkin methods) have been applied in the context of the NS equations to discretize the momentum advection terms, see for example   \cite{maday:1990},  \cite{xiu:2001}, \cite{xiu:2005}, \cite{xu:2002} and the review in \cite{bermejo:2016}. 
SL methods allow to achieve stability with large time step values without the need to solve
linear or nonlinear systems, as in typical implicit discretizations. Furthermore, due to their direct approximation of the advection  evolution operator,  their accuracy is known to be maintained also for large values of the time step, see, e.g., \cite{falcone:1998}. This contrasts with the typical behavior of implicit time discretization methods, which sacrifice accuracy for stability when the time step value is large, see, e.g., \cite{lambert:1991}.
In recent years,    SL methods have also  been successfully extended to yield accurate and
unconditionally stable explicit discretizations of parabolic equations,  see, e.g.,
   \cite{bonaventura:2014}, \cite{bonaventura:2016a}, \cite{camilli:1995},   \cite{ferretti:2010}, \cite{milstein:2002}, \cite{milstein:2000}, \cite{milstein:2001}     and the review presented in~\cite{falcone:2013}.

In the present work,  we show that also the diffusive terms in the  NS equations
can be successfully treated in SL fashion, thus yielding
an unconditionally stable method for their solution which only requires
the solution of a single algebraic system in the discrete pressure unknown 
per time step.  This idea extends previous work by the same authors
\cite{bonaventura:2020a}, \cite{bonaventura:2018},  in which preliminary, first order versions of the approach proposed here were introduced. 
More specifically, we show that  the fully second order SL method
for advection and diffusion presented in \cite{bonaventura:2021b} can be combined 
into a semi-implicit, SL discretization of the weakly compressible NS equations.  This is done following a blueprint successfully employed in many numerical weather
prediction methods, see, e.g., \cite{tanguay:1990}, \cite{bonaventura:2000}, 
\cite{tumolo:2015} and many others.

The resulting technique allows to solve accurately and efficiently the weakly compressible Navier--Stokes equations for constant density fluids with speed of sound taking values at least up
to $10^4 $  $\textrm{ms}^{-1}$,  thus allowing its application to model water flow in standard conditions. Alternatively, from a mathematical viewpoint, this technique can be seen as the 
application of an artificial compressibility approach  to the incompressible NS equations \cite{chorin:1967}, \cite{shen:1995}. The use of the weakly compressible equations
allows to avoid the difficulties that arise in projection methods to guarantee 
second order  accuracy in time and to define appropriate boundary conditions for the intermediate steps, see, e.g., the review in \cite{guermond:2006}.
Notice that fully SL methods for the NS equations have also been proposed in \cite{belopolskaya:2003}, \cite{milstein:2012}, which present and analyze methods based on a stochastic approach.   Furthermore, the link between methods for weakly compressible and incompressible flows has been investigated in depth in the atmospheric modeling community, giving rise to numerical methods that can seamlessly be applied to both regimes, see, e.g., \cite{benacchio:2019}, \cite{benacchio:2014},   \cite{smolarkiewicz:2014} and the discussions therein.

The proposed method is presented in two dimensions only, on  unstructured meshes of triangles, but its extension to three dimensions does not entail any structural change in the method. While it is true that, due to the need to locate the feet of characteristics, SL schemes are typically implemented on structured meshes,  efficient implementations on unstructured meshes  have also been recently proposed, see, e.g., \cite{cacace:2022}.

The paper is organized as follows. In Section \ref{sec:equations} we review the basic facts about NS equations in their incompressible and weakly compressible form, while in Section \ref{sec:fullysl} a first form for the fully SL scheme is presented. Specific implementations with different space reconstructions, as well as the treatment of boundary conditions, are described in Section \ref{sec:spat_disc}. Finally, Section \ref{sec:results} provides a quantitative validation of the scheme on a whole set of benchmarks. Some numerical results are presented in detail in the Appendix.

\pagebreak

\section{The Navier--Stokes equations}
\label{sec:equations}
The constant density, incompressible Navier--Stokes equations can be written in two space dimensions and in non-dimensional form as

\begin{align}\label{eq:21}
&\frac{\partial \bm{u}}{\partial t} + \left( \bm{u} \cdot \nabla \right) \bm{u}  = -\nabla p + \frac1{\mathrm{Re}} \Delta \bm{u}  && (x,t)\in\Omega \times \left( 0,T \right), \nonumber \\
&\nabla\cdot \bm{u}= 0 &&   (x,t)\in\Omega \times \left( 0,T \right), \\
&\bm{u} \left( x,t \right)= \bm{b} \left( x, t \right) &&  (x,t)\in\partial \Omega \times \left( 0,T \right), \nonumber\\
&\bm{u} \left( x,0 \right)= \bm{u}_0 \left( x \right) && x\in\Omega. \nonumber
\end{align}
Here, the unknowns are the velocity field $ \bm{u}: \Omega\times[0,T]\to \mathbb{R}^2$ and the pressure $p:\Omega\times[0,T]\to \mathbb{R},$ 
$T $ is the final solution time, $\Omega\subset \mathbb{R}^2$ is an open bounded domain, $ \bm{u}_0: \Omega\times[0,T]\to \mathbb{R}^2$ an initial velocity field, $ \bm{b}: \partial \Omega\times[0,T]\to \mathbb{R}^2$  a boundary condition such that $\int_{\partial \Omega}\bm{n} \cdot \bm{b} \mathrm{d} \gamma = 0$ (with $\bm{n}$ external normal of $\partial\Omega$).
The parameter $\mathrm{Re},$ known as the Reynolds number, see e.g. \cite{temam:2005}, is usually defined as
$\mathrm{Re}={\cal U}{\cal L}/\nu,$ where
$ {\cal U}, {\cal L}$ are reference values for the flow velocity and length, respectively, and $\nu$ denotes the kinematic viscosity.
 
We then introduce the following weakly
compressible extension of equations \eqref{eq:21},

\begin{align}\label{eq:compart}
& \frac{D \bm{u}}{D t}=
-\nabla p +\frac1{\mathrm{Re}} \Delta \bm{u}  && (x,t)\in\Omega \times \left( 0,T \right), \nonumber \\
& \frac {1}{c^2}\frac{\partial p}{\partial t} =- \nabla\cdot \bm{u} && (x,t)\in\Omega \times \left( 0,T \right), \\
& \bm{u} \left( x,t \right)= \bm{b} \left( x, t \right) && (x,t)\in\partial \Omega \times \left( 0,T \right), \nonumber\\
& \bm{u} \left( x,0 \right)= \bm{u}_0 \left( x \right) &&  x\in\Omega, \nonumber
\end{align}
where we have now denoted the Lagrangian derivative as
$$
  \frac{D }{D t} = \frac{\partial  }{\partial t} + \left( \bm{u} \cdot \nabla \right) $$
 and $c$ denotes the speed of sound. These equations are used
 in artificial compressibility approaches, 
 see e.g. \cite{ohwada:2010}.
 They
  allow in principle to study the propagation of sound waves in a constant density, weakly compressible fluid, 
  if sufficiently small steps are chosen for time discretization. On the other hand, the constant $1/c^2$ can also be interpreted as a stabilization parameter, since in the applications considered here
  the approximation of incompressible flow is valid and the time steps we seek to employ do not allow for the accurate resolution
  of sound waves. Notice also that, in contrast to what is usually done when modeling fully compressible fluids, see e.g. among many others
  \cite{tanguay:1990}, \cite{bonaventura:2000}, 
\cite{tumolo:2015}, the pressure equation does not include advection terms. This is appropriate in the large sound speed limit considered in this work and consistent with the interpretation of the method to be described in the following as an implicit artificial compressibility approach.

\section{The fully semi-Lagrangian numerical method}
 \label{sec:fullysl}
 
For the purpose of defining a general space discretization, we consider  a conforming tessellation $\mathcal{T}_{h}$ of the domain in polygons, where $h$ denotes a measure of the mesh resolution. For simplicity, only tessellations composed  of   triangles   will be considered in what follows, but quadrilateral,  hybrid
or more general polygonal meshes could be also considered by appropriate re-definitions of the operators involved in the discretization.
We denote by $x_j$ the nodes of the space grid and introduce two distinct sets
\begin{equation}
\label{eq:nodes}
  \mathcal{G}_h^{\bm{u}}=\{x_j, \; x_j \in  \Omega \quad  j\in\mathcal{I}^{\bm{u}} \}  \ \ \ \ 
  \quad \mathcal{G}_h^{p}=\{x_j, \; x_j \in  \Omega \quad j\in \mathcal{I}^p\},
  \end{equation}
for the velocity and pressure discrete degrees of freedom, respectively.
Here, $ \mathcal{I}^{\bm{u}},\mathcal{I}^p$ denote the corresponding sets of indices. We then define
  Lagrangian basis functions $\phi_j,\psi_j$ associated to $\mathcal{G}_h^{\bm{u}}$, $\mathcal{G}_h^{p}$
  respectively, see, e.g., \cite{quarteroni:1994}. At this stage, we need not specify the polynomial degrees for these basis functions. Possible choices will be discussed in Section \ref{sec:spat_disc}.
We then denote the discrete approximations of velocity and pressure at a given node $(x_j,t_n)$ of the space-time mesh by $ \bm{u}_j^n$, $p_j^n$, respectively, while the polynomial interpolations based on these nodal values will be denoted as 
 \begin{equation}
 \label{eq:interpol}
 \bm{U}^n(x)=\sum_{j\in\mathcal{I}^{\bm{u}}}\bm{u}_j^n\phi_j(x), \ \ \ \ \ P^n(x)=\sum_{j\in\mathcal{I}^p}p_j^n\psi_j(x),
\end{equation}
where, in the case of velocity, the interpolation should be intended in vector form.
 Notice that these are continuous functions whose derivatives exist and are continuous almost everywhere.
 In particular, the differential operators $\nabla\cdot \bm{U}^n(x)$ and $\nabla P^n(x)$, computed based on these expressions, are well-defined and continuous within each element. On the other hand, at the nodes belonging to $\mathcal{G}_h^{\bm{u}}$ and $\mathcal{G}_h^{p}$, where the continuous divergence and gradient operators may not be well-defined, discrete linear operators ${\rm div}$ and ${\bf grad}$ acting on the set of nodal values  $\bm{u}_j^n$ and $p_j^n$ to provide nodal values ${{\rm div }(\bm{u})_j^n}$ and ${{\bf grad}(p)_j^n}$ can be defined by taking appropriate averages of the limiting values from adjacent elements. The specific form of these discrete operators depends on the choice of polynomial spaces and  will be discussed in detail in Section \ref{sec:spat_disc}.

\begin{figure}
    \centering
    \includegraphics[width=0.3\linewidth]{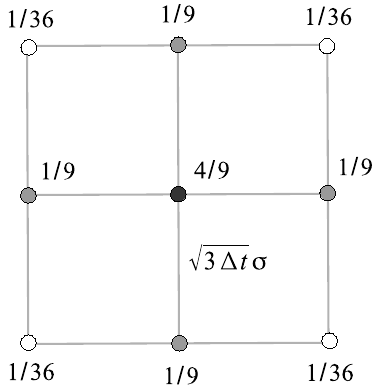}
    \caption{``Stochastic'' displacements $\sqrt{3\Delta t}\,\sigma e_k$ and corresponding weights for the scheme \eqref{cnstream}}
    \label{fig:disp}
\end{figure}

   In order to derive a second order method with respect to the time step, we follow the approach proposed
   in \cite{bonaventura:2021b} and define generalized characteristics (or streamlines) as the solutions of
 the stochastic differential equation:
$$
\mathrm{d} X=-  \bm{u}(X(s),s) {\mathrm d} s+\sigma {\mathrm d} W(s),\quad  X(t_{n+1})= x_j
$$
for each $x_j \in\mathcal{G}_h^{\bm{u}} $ and
for $s\in [0,\Delta t]$, $\sigma=\sqrt{2 /\mathrm{Re}}$, where $W(s)$ denotes a standard 2-dimensional Wiener process.
Applying the implicit weak method of order 2 defined in \cite{kloeden:1992} for the approximation of the streamlines, 
 we denote by 
 \begin{equation}
 \label{disp2}
 z^{n+1}_{k,j}= X^k_{\Delta t}(x_j,t_{n+1};t_n)
  \ \ \ \ (k=1,\dots,9)
  \end{equation}
the solutions of the nonlinear equations
\begin{equation}
\label{cnstream}
z^{n+1}_{k,j}= x_j-\frac{\Delta t}{2}\left(\bm{u}(x_j,t_{n+1})+\bm{u}(z^{n+1}_{k,j},t_{n}) \right)+\sqrt{3\Delta t}\,\sigma  e_k.
\end{equation}
Here, we denote by $e_k \ (k=1,\dots,9)$ the vectors:
$$
e_1=\left(\begin{array}{c}
0\\
0
\end{array}\right),\quad
e_2=\left(\begin{array}{c}
0\\
1
\end{array}\right),\quad
e_3=\left(\begin{array}{c}
 0\\
-1
\end{array}\right),$$
$$
e_4=\left(\begin{array}{c}
1\\
0
\end{array}\right),\quad
e_5=\left(\begin{array}{c}
-1\\
 0
\end{array}\right),\quad
e_6=\left(\begin{array}{c}
1\\
1
\end{array}\right),$$
$$
e_7=\left(\begin{array}{c}
 1\\
-1
\end{array}\right),\quad
e_8=\left(\begin{array}{c}
-1\\
 1
\end{array}\right),\quad
e_9=\left(\begin{array}{c}
-1\\
-1
\end{array}\right).
$$
These vectors are used to generate a discrete approximate distribution of the increment $\Delta W$ in the form
$$
\mathbb{P}\left(\Delta W=\sqrt{3\Delta t}\,\sigma e_k\right)=\alpha_k,
$$
with probabilities
$$
\alpha_1=4/9,\quad \alpha_2=\alpha_3=\alpha_4=\alpha_5=1/9,
\quad\alpha_6=\alpha_7=\alpha_8=\alpha_9=1/36.
$$
We show in Fig. \ref{fig:disp} a graphical representation of the vectors $\sqrt{3\Delta t}\,\sigma e_k$ and of the corresponding weights $\alpha_k$. In order to achieve second-order accuracy, this discrete distribution is constructed so that its moments match the corresponding moments for the increments $\Delta W$ of the Brownian process up to the fifth order, see again \cite{kloeden:1992}.
Method \eqref{cnstream} can be rewritten in terms of the displacements
$\delta^{n+1}_{k,j}=z^{n+1}_{k,j}-x_j $ as
\begin{equation}
\label{cnstream_disp}
 \delta^{n+1}_{k,j}=-\frac{\Delta t}{2}\left(\bm{u}(x_j,t_{n+1})
+\bm{u}(x_j+\delta_{k,j},t_{n}) \right)+\sqrt{3\Delta t}\,\sigma e_k,
\end{equation}
thus yielding an implicit method that is a natural extension to stochastic differential equations of that introduced in \cite{robert:1982} and commonly used in meteorological applications for the computation of streamlines in SL methods. 
The time-discrete SL approximation of equations \eqref{eq:compart} can then be defined as

\begin{eqnarray}
 \label{SL_NS}
\bm{u}_j^{n+1} &=& \sum_{k=1}^9 \alpha_k \left( \bm{U}^n (z^{n+1}_{k,j})
-\frac{\Delta t}{2} \nabla P^{n}( z^{n+1}_{k,j})\right)\nonumber \\
&&-  \frac{\Delta t}2   {\bf grad}(p)_j^{n+1}   \quad \quad j\in \mathcal{I}^{\bm{u}},\\
\frac{p_j^{n+1}}{c^2} &=&   \frac{p_j^{n}}{c^2}  
-\frac{\Delta t}{2}     { \rm div}(\bm{u})_j^{n}
-  \frac{\Delta t}2  { \rm div}(\bm{u})_j^{n+1}    \quad \quad j\in \mathcal{I}^p. \nonumber 
\end{eqnarray}  
Substituting  the discrete values $\bm{u}_j^{n+1}$ into the pressure equation, one obtains 
 \begin{equation}
 \label{SL_NS_Helm}
 \frac{p_j^{n+1}}{c^2} -   \frac{\Delta t^2}4 {\rm div} ( {\bf grad}\ p)_j^{n+1} = {\cal F}_j^n,
 \quad \quad j\in \mathcal{I}^p
 \end{equation}
 where the explicit terms have been collected in

 \begin{equation*}
 {\cal F}_j^n = \frac{p_j^{n}}{c^2} -\frac{\Delta t}{2}{\rm div}(\bm{u})_j^{n}- \frac{\Delta t}2  {\rm div}\left [
 \sum_{k=1}^9 \alpha_k \left( \bm{U}^n (z^{n+1}_{k,\cdot})
-\frac{\Delta t}{2}   \nabla P^{n} (z^{n+1}_{k,\cdot})\right)\right]_j .
\end{equation*}
For several relevant cases, equation \eqref{SL_NS_Helm} represents a linear system whose matrix is symmetric and positive definite.
Furthermore, for all consistent discretizations the use of the compressible equations results in a non-singular linear system, also in the case of homogeneous Neumann boundary conditions.

Notice that the time-discrete approximation \eqref{SL_NS} actually obtains second-order consistency with respect to $\Delta t$. In fact, dropping space discretization and using the exact solution in the scheme, i.e., setting $\bm u_j^n=\bm u(x_j,t_n)$, $\bm{U}^n (z^{n+1}_{k,j})=\bm u(z^{n+1}_{k,j},t_{n+1})$, $P^{n}(z^{n+1}_{k,j})=p(z^{n+1}_{k,j},t_n)$, we see that the momentum equation is discretized in time according to the implicit, second order scheme of \cite{kloeden:1992}, whereas the pressure equation is discretized via the Crank--Nicolson scheme. 
Once considered as a semi-discrete approximation, the consistency error of \eqref{SL_NS} is therefore $O(\Delta t^2)$. We will soon discuss the effect of space discretization.

\section{Specific spatial discretizations}
\label{sec:spat_disc}

In this Section, we discuss several possible realizations of the previous approach on unstructured triangular meshes.
For this purpose, we introduce some notation to describe the grid topology and geometry.  
We denote by  $ {\cal T}_h$ the space mesh and by $ \tau \in {\cal T}_h$   the generic mesh element, where
$$ h=\max\{{\rm diam}(\tau) \vert \tau \in {\cal T}_h \}. $$ 
We also set 
$$ H=\min\{{\rm diam}(\tau) \vert \tau \in {\cal T}_h \}, $$
for the purpose of simplifying the definition of the stability parameters.
The set of all edges of the mesh is denoted by $\cal E $
and   $ \iota \in{\cal E}$ denotes the generic edge of  an element.  
$ {\cal T}(\iota) $  denotes the elements adjacent to edge $\iota.$ 
By a slight abuse of notation,  we will also use ${\cal E} $ to denote the midpoints of the edges, 
which are in a one-to-one correspondence with the edges
themselves.
We then denote by ${\cal E }(\tau)$    the set of all edges of element $\tau $ and  ${\cal C }(\tau)$ 
the set of all elements which have edges in common with element $\tau.$ The set of all vertices is denoted by ${\cal V}$
and the generic vertex of an element is denoted by $ \upsilon \in {\cal V}, $    while ${\cal C }(\upsilon)$ denotes 
the set of all elements of which $\upsilon $ is a vertex and ${\cal V}(\tau) $ denotes the set of the vertices belonging to element $\tau.$
 The area of element $\tau$ is denoted by $ A_\tau$. The notations introduced above are summarized in Table \ref{symbols}.
 
\begin{table}[!t]  
 \centering
\begin{tabular} 
[c]{|c|c|}\hline 
{ \small  Symbol }  & {\small  Mesh component }  \\ \hline 
$ {\cal T}_h $ 
& mesh (set of all elements) \\
\hline 
$\tau $   & { mesh element  }\\ 
\hline 
$ \upsilon $    & { vertex   } \\
\hline 
 $ \iota $   &   edge  \\
 \hline 
 $ A_{\tau} $ & {area of element $\tau$ }\\
 \hline 
${\cal E }$  & {set of all edges}\\
\hline 
${\cal E }(\tau)$  & {edges of element $\tau$ }\\
\hline 
${\cal C }(\upsilon)$ & {elements of which $\upsilon$ is a vertex}\\
\hline 
${\cal C }(\tau)$ & {elements which have edges in common with $\tau$}\\
\hline 
${\cal V}$  & set of all vertices \\
\hline 
${\cal V}(\tau) $  & vertices of element $\tau $ \\
\hline 
$ {\cal T}(\iota) $ 
& elements adjacent to edge $\iota$ \\
\hline 
\end{tabular} 
\vskip.2cm
\caption{List of symbols used for the description of the mesh.}%
\label{symbols} 
\end{table}

\subsection{The $\mathbb{P}_1$--$\mathbb{P}_1$ case}
\label{ssec:p1p1}
In case equal first degree polynomial bases are employed for both velocity and pressure, one has $\mathcal{G}_h^{\bm{u}}=\mathcal{G}_h^{p}={\cal V}$, so that both sets of nodes coincide with the set of mesh vertices.
We denote the elements of ${\cal V}(\tau)$ as $\upsilon_1(\tau),\upsilon_2(\tau),\upsilon_3(\tau)$, respectively,
and their coordinates as $(\xi_i(\tau),\eta_i(\tau))$, $i=1,2,3$. 
In what follows, we will write for conciseness $\upsilon_1,\upsilon_2,\upsilon_3 $ and $(\xi_i,\eta_i)$, $i=1,2,3.$
We will also assume that the vertices of a given triangle are numbered as $i=1,2,3$ in counterclockwise order and denote the values of a scalar function $g$ at the vertices as $g_i$, $i=1,2,3$. 
The generic piecewise linear function $g$ can be represented for $(x,y)\in\tau $ using Lagrange basis functions  $\phi_i$, $i=1,2,3$ as:
\begin{eqnarray}
\label{eq:p1function}
 g(x,y)&=& \sum_{i=1}^3 g_i\phi_i(x,y)\nonumber\\
&=&g_1\left [1 -\frac{(x-\xi_1)(\eta_3-\eta_2)-(y-\eta_1)(\xi_3-\xi_2)}{2A_{\tau}} \right]\nonumber \\
&&+g_2\frac{(x-\xi_1)(\eta_3-\eta_1)-(y-\eta_1)(\xi_3-\xi_1)}{2A_{\tau}}\nonumber \\
&&+g_3\frac{(y-\eta_1)(\xi_2-\xi_1)-(x-\xi_1)(\eta_2-\eta_1)}{2A_{\tau}}
\end{eqnarray}
For  the pressure gradient approximation, one first defines the natural piecewise constant gradient
$${\bf grad}(p)_{\tau}=( {\rm grad}(p)_{\tau,x},{\rm grad}(p)_{\tau,y}),$$
whose components are given by
\begin{eqnarray}
\label{eq:gradt}
{\rm grad}(p)_{\tau,x}&=& \frac{p_{\upsilon_1}(\eta_2-\eta_3)}{2A_{\tau}}+\frac{p_{\upsilon_2}(\eta_3-\eta_1)}{2A_{\tau}}
+\frac{p_{\upsilon_3}(\eta_1-\eta_2)}{2A_{\tau}}\nonumber \\
{\rm grad}(p)_{\tau,y}&=& \frac{
p_{\upsilon_1}(\xi_3-\xi_2)}{2A_{\tau}}+\frac{p_{\upsilon_2}(\xi_1-\xi_3)}{2A_{\tau}}+\frac{p_{\upsilon_3}(\xi_2-\xi_1)}{2A_{\tau}}
\end{eqnarray}
 associated to each element. One then
defines, following similar approaches introduced e.g. in \cite{perot:2000},
 \begin{equation}
 \label{eq:gradv}
{\bf grad}(p)_{\upsilon} =\frac{1}{A_{\upsilon}}\sum_{\tau\in{\cal C }(\upsilon)} A_{\tau}{\bf grad}(p)_{\tau} \quad \quad
\quad
A_{\upsilon}=\sum_{\tau\in{\cal C }(\upsilon)} A_{\tau}.
\end{equation}
To introduce the divergence approximation, let  ${\bm u}_{\upsilon}=(u_{\upsilon},v_{\upsilon}), $
where $u_{\upsilon},v_{\upsilon} $  denote the components of the velocity vector at vertex $\upsilon$ in the $x$ and $y$ directions, respectively.
Using definitions \eqref{eq:gradt}
one obtains the  natural piecewise constant divergence associated to each element
\begin{eqnarray}
\label{eq:divt}
{\rm div}({\bm u})_{\tau}&=&
\frac{u_{\upsilon_1}(\eta_2-\eta_3)}{2A_{\tau}} + \frac{u_{\upsilon_2}(\eta_3-\eta_1)}{2A_{\tau}} \nonumber \\
&&+\frac{u_{\upsilon_3}(\eta_1-\eta_2)}{2A_{\tau}}
+\frac{v_{\upsilon_1}(\xi_3-\xi_2)}{2A_{\tau}}
\nonumber \\
&&+\frac{v_{\upsilon_2}(\xi_1-\xi_3)}{2A_{\tau}}
+\frac{v_{\upsilon_3}(\xi_2-\xi_1)}{2A_{\tau}}
\end{eqnarray}
and sets then
 \begin{equation}
 \label{eq:divv}
{\rm div}({\bm u})_{\upsilon} =\frac{1}{A_{\upsilon}}\sum_{\tau\in{\cal C }(\upsilon)} A_{\tau}{\rm div}({\bm u})_{\tau}.
\end{equation}
As a consequence, the linear operator ${\rm div}\,{\bf grad} $ is given in this case by
 \begin{eqnarray}
 \label{eq:divgradv}
{\rm div}({\bf grad}\, p)_{\upsilon} &=&\frac{1}{A_{\upsilon}}\sum_{\tau\in{\cal C }(\upsilon)} A_{\tau}{\rm div}({\bf grad}\, p)_{\tau}
\end{eqnarray}
Last, we briefly discuss consistency and stability of this space discretization. Note that the momentum equation (as shown, for example, in \cite{falcone:2013}) has a consistency estimate of the form $O(\Delta t^2 + h^2/\Delta t)$, if the approximation of the explicit term $\mathcal F_j^n$ in \eqref{SL_NS_Helm} is at least first-order accurate. On the other hand, this is true since \eqref{eq:gradv} and \eqref{eq:divv} perform convex combinations of approximations which are first-order on each element. Concerning stability, we note that the $\mathbb P_1$ reconstruction produces a monotone and $L^\infty$ stable scheme for the linearized momentum equation (see \cite{falcone:2013}), so we expect a stable behavior in the nonlinear case as well.

In this $\mathbb P_1 - \mathbb P_1$ case, time and space discretization produce unbalanced errors (second order in time, first order in space), which suggest that the scheme may work more efficiently under large Courant numbers; this will be confirmed by numerical tests.

\subsection{The $\mathbb{P}_2$--$\mathbb{P}_1$ case}
\label{ssec:p2p1}
\begin{figure}
    \centering
    \includegraphics[width=0.6\linewidth]{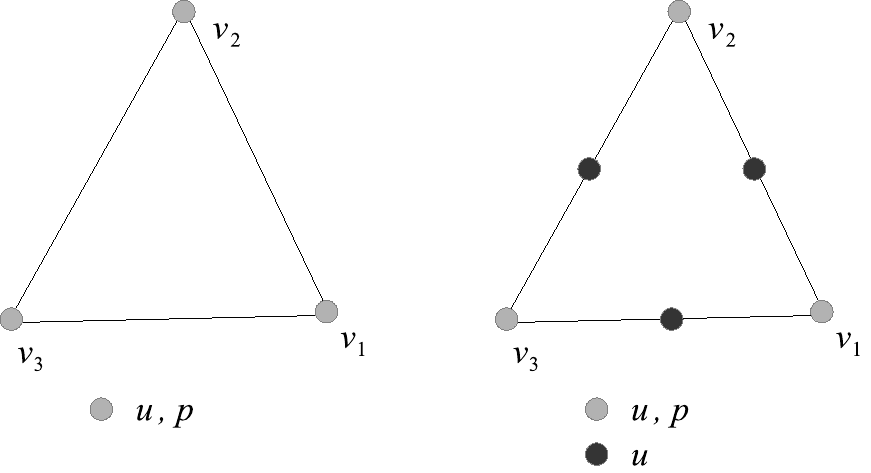}
    \caption{Degrees of freedom for velocity $\bm u$ and pressure $p$ in the $\mathbb P_1$--$\mathbb P_1$ (left) and $\mathbb P_2$--$\mathbb P_1$ cases (right)}
    \label{fig:dof}
\end{figure}

In this case, one has that  $\mathcal{G}_h^{p}={\cal V}, $
while
$\mathcal{G}_h^{\bm{u}}= {\cal V}\cup {\cal E}. $ 
We will again assume that the vertices of a given triangle are numbered as
$ i=1,2,3 $ in counterclockwise ordering and we will denote the values of a scalar function $g$ at the vertices as $g_i, i=1,2,3. $ 
However, also nodal values at the edge midpoints are necessary to identify a quadratic approximation of the velocity components. Here, the midpoints will be labeled as $(i,i+1)$,  where the index $i$ is assumed to be periodic over $i=1,2,3$.
The distribution of the degrees of freedom on an element in the $\mathbb P_1$--$\mathbb P_1$ and $\mathbb P_2$--$\mathbb P_1$ cases is summarized in Figure \ref{fig:dof}.
The pressure gradient approximation in this case is still given by \eqref{eq:gradv}, but a pressure gradient will be required at the midpoints of the edges. This can be defined as
\begin{equation}
 \label{eq:gradio}
{\bf grad}(p)_{\iota} =\frac{1}{A_{\iota}}\sum_{\tau\in{\cal T }(\iota)} A_{\tau}{\bf grad}(p)_{\tau} \quad \quad
\quad
\end{equation}
where one defines
\begin{equation}
A_{\iota}=\sum_{\tau\in{\cal T }(\iota)} A_{\tau}.
\end{equation}
The generic piecewise quadratic function $g$ can be represented for $(x,y)\in\tau $ 
using Lagrange basis functions  $\phi_i, \phi_{i,i+1} \ \ i=1,2,3 $ 
as:
\begin{eqnarray}
\label{eq:p2function}
 g(x,y)&=& \sum_{i=1}^3 g_i\phi_i(x,y) + \sum_{i=1}^3 g_{i,i+1}\phi_{i,i+1}(x,y) \nonumber\\
&=&g_1\left [1 -\frac{(x-\xi_1)(\eta_3-\eta_2)-(y-\eta_1)(\xi_3-\xi_2)}{2A_{\tau}} \right ] \nonumber \\
&&\times\left [1 -\frac{(x-\xi_1)(\eta_3-\eta_2)-(y-\eta_1)(\xi_3-\xi_2)}{A_{\tau}} \right ] \nonumber\\
&&+g_2\left[\frac{(x-\xi_1)(\eta_3-\eta_1)-(y-\eta_1)(\xi_3-\xi_1)}{2A_{\tau}}\right]\nonumber \\
&&\times \left[\frac{(x-\xi_1)(\eta_3-\eta_1)-(y-\eta_1)(\xi_3-\xi_1)}{A_{\tau}} -1\right]\nonumber \\
&&+g_3\left[\frac{(y-\eta_1)(\xi_2-\xi_1)-(x-\xi_1)(\eta_2-\eta_1)}{2A_{\tau}}\right]\nonumber \\
&&\times\left[\frac{(y-\eta_1)(\xi_2-\xi_1)-(x-\xi_1)(\eta_2-\eta_1)}{A_{\tau}}-1\right] \nonumber \\
&&+g_{1,2}\left [1 -\frac{(x-\xi_1)(\eta_3-\eta_2)-(y-\eta_1)(\xi_3-\xi_2)}{2A_{\tau}} \right ] \nonumber \\
&&\times 2 \frac{(x-\xi_1)(\eta_3-\eta_1) - (y-\eta_1)(\xi_3-\xi_1)}{A_{\tau}}   \nonumber\\
&&+g_{2,3}\frac{(x-\xi_1)(\eta_3-\eta_1)-(y-\eta_1)(\xi_3-\xi_1)}{A_{\tau}}\nonumber \\
&&\times\frac{(y-\eta_1)(\xi_2-\xi_1)-(x-\xi_1)(\eta_2-\eta_1)}{A_{\tau}}\nonumber \\
&&+g_{3,1}\left [1 -\frac{(x-\xi_1)(\eta_3-\eta_2)-(y-\eta_1)(\xi_3-\xi_2)}{2A_{\tau}} \right ] \nonumber \\
&&\times 2 \frac{(y-\eta_1)(\xi_2-\xi_1)-(x-\xi_1)(\eta_2-\eta_1)}{A_{\tau}}. 
\end{eqnarray}
Computing derivatives as
\begin{eqnarray}
\label{eq:p2functionder}
 \frac{\partial g}{\partial x}&=& \sum_{i=1}^3 g_i\frac{\partial\phi_i}{\partial x} + \sum_{i=1}^3 g_{i,i+1}\frac{\partial\phi_{i,i+1}}{\partial x}  \nonumber\\
 \frac{\partial g}{\partial y}&=& \sum_{i=1}^3 g_i\frac{\partial\phi_i}{\partial y} + \sum_{i=1}^3 g_{i,i+1}\frac{\partial\phi_{i,i+1}}{\partial y}   
\end{eqnarray}
one then obtains for the divergence at the vertex $\upsilon_1(\tau)$ of element $\tau$
\begin{eqnarray}
\label{eq:divtp2}
{\rm div}({\bm u})_{\upsilon_1(\tau)}&=&
\sum_{i=1}^3 u_{\upsilon_i}\frac{\partial\phi_i}{\partial x}(\xi_1,\eta_1) + \sum_{i=1}^3 u_{\iota_{i,i+1}}\frac{\partial\phi_{i,i+1}}{\partial x} (\xi_1,\eta_1)
\nonumber\\
&&+
\sum_{i=1}^3 v_{\upsilon_i}\frac{\partial\phi_i}{\partial y}(\xi_1,\eta_1) + \sum_{i=1}^3 v_{\iota_{i,i+1}}\frac{\partial\phi_{i,i+1}}{\partial y} (\xi_1,\eta_1)
\end{eqnarray}
and similar expressions at 
$\upsilon_2, \upsilon_3.$  
The complete divergence associated to a vertex $\upsilon$ is then computed by averaging the contributions associated with each element to which that vertex belongs:
\begin{equation}
 \label{eq:divvp2}
{\rm div}({\bm u})_{\upsilon} =\frac{1}{A_{\upsilon}}\sum_{\tau\in{\cal C }(\upsilon)} A_{\tau}{\rm div}({\bm u})_{\upsilon(\tau)}.
\end{equation}
Concerning consistency and stability, we note that the approximation of the pressure equation remains second-order. As for the momentum equation, the same remarks of the $\mathbb P_1 - \mathbb P_1$ case (but with second-order accuracy) apply for the approximation of the explicit term ${\cal F}_j^n$, and therefore the consistency estimate (see \cite{falcone:2013}) is $O(\Delta t^2 + h^3/\Delta t)$, i.e., second-order under linear refinements. A general proof of stability for the $\mathbb P_2$ interpolation in the SL approximation remains an open problem, but a stability analysis in a von Neumann-like framework in one space dimension has been recently given in \cite{ferretti:2026}.

SL techniques also allow to perform the upstream interpolation  with methods that do not coincide with
the natural finite element interpolation associated to the given discretization of the gradient and divergence operators. Therefore, while it is natural 
to employ $\mathbb{P}_1$ and $\mathbb{P}_2 $ reconstructions for upstream interpolation when applying the discretizations outlined in Sections \ref{ssec:p1p1} and \ref{ssec:p2p1}, respectively, it is also possible to use higher order interpolation procedures in \eqref{SL_NS} instead of the natural finite element interpolant
\eqref{eq:interpol}, so as to increase the accuracy of the resulting method. In particular, as is well known among SL practitioners, this has the advantage of reducing errors associated with the nonlinear momentum advection terms. 
In Section \ref{sec:results}, we also 
present results obtained using cubic interpolation in \eqref{SL_NS}
instead of the natural finite element interpolant \eqref{eq:interpol}, while  either $\mathbb{P}_1-\mathbb{P}_1 $ or $\mathbb{P}_2-\mathbb{P}_1 $
discretizations are still
used for the pressure gradient and divergence terms.

\subsection{Boundary conditions}
\label{ssec:boundary}
While the treatment of boundary conditions is standard for the pressure equation, special care should be taken in the SL approximation of the momentum equation, when close to the boundary.
The numerical analysis of  boundary conditions within SL
schemes, including oblique (and in particular Neumann) conditions and
Dirichlet conditions has been addressed in related frameworks in
\cite{CalzolaCarliniDupuisSilva2022} and \cite{CarliniPicarelliSilva2025},
respectively.
In this work, we follow the extrapolation approach  extensively described in \cite{bonaventura:2021b}, in order to preserve second order accuracy at the boundaries. More specifically, the method extrapolates the internal values of the numerical solution at the points $z_{k,j}^{n+1}$, whenever some of them fall outside $\Omega$.

We briefly review this technique, which is described in full detail in \cite{bonaventura:2021b}. We start by considering, in addition to the basic mesh $\mathcal{G}_h^{\bm u}$, a second mesh $\mathcal{G}_{ex}^{\bm u}$, used only for extrapolation, formed by a single layer of elements having their external side along the boundary of $\Omega$. The size parameter of this latter mesh is $\Delta_{ex}$, and the degrees of freedom are chosen as in 
$\mathbb{P}_2$
interpolation. Stability reasons force the parameter $\Delta_{ex}$ to be  at least of the same order of magnitude as the maximum distance between the points $z_{k,j}^{n+1}$ and $\Omega$. In this case, since the leading term of the displacement $z_{k,j}^{n+1}-y_i$ is given by the ``stochastic'' term, then $\Delta_{ex}\sim \sqrt{\Delta t}$ (more precisely, $\Delta_{ex}=C_{ex}\sqrt{\Delta t}$ for a sufficiently large $C_{ex}$). Unlike \cite{bonaventura:2021b}, in the present work we use a triangular $\mathbb{P}_2$ extrapolation mesh with $6$ degrees of freedom per element, rather than a rectangular $\mathbb{Q}_2$ one. This technique, as shown in \cite{bonaventura:2021b}, produces an error term of order $O(\Delta t^2)$, and is therefore compatible with the time discretization used.

\begin{figure}
    \centering
    \includegraphics[height=6cm]{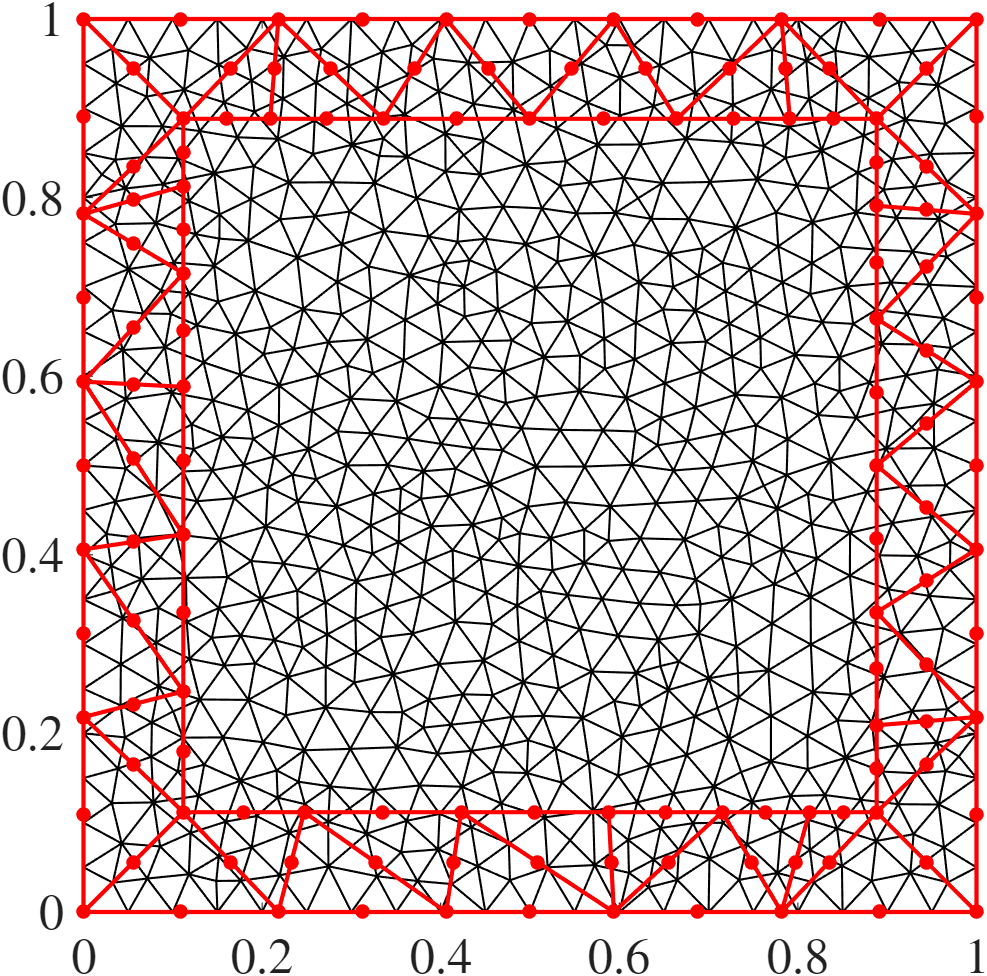}
    \caption{Example of interpolation grid (black) and extrapolation grid (red) for boundary conditions.}
    \label{fig:extrap}
\end{figure}

In Fig. \ref{fig:extrap} we show, as a simple example, a square domain $\Omega=(0,1)\times(0,1)$, for which the standard mesh $\mathcal{G}_h^{\bm u}$ is formed by the black triangular elements and the mesh $\mathcal{G}_{ex}^{\bm u}$ is formed by the red triangular $\mathbb{P}_2$ elements, which follow the standard construction, and whose nodes are denoted as red dots. The values on the nodes of $\mathcal{G}_{ex}^{\bm u}$ are assigned by interpolating the values at $\mathcal{G}_h^{\bm u}$ for internal nodes of $\mathcal{G}_{ex}^{\bm u}$, and by the Dirichlet boundary condition if the nodes lie along the boundary $\partial \Omega$.

\subsection{Implementation details}
\label{ssec:implementation}
The method outlined in Section \ref{sec:fullysl} has been implemented in MATLAB. The computational domain is discretized using an unstructured Delaunay triangular mesh generated by the MATLAB function {\tt initmesh}, with the desired spatial resolution controlled by prescribing the maximum mesh edge length through the function parameter ${\rm Hmax} = \Delta x$. Such a mesh is generated once at the beginning of the simulation and kept fixed throughout the entire time evolution.
For the cubic interpolation used in some variants of the SL method, the MATLAB function {\tt griddata}
was used. To approximate the characteristic curves in \eqref{cnstream_disp} we used a Crank--Nicolson scheme, and to avoid the implicit dependence on the drift at the subsequent time, its value at that stage is approximated using a linear extrapolation based on the two previous time steps. The resulting nonlinear equation for the characteristic is then solved by fixed-point iterations until convergence within a prescribed tolerance of $10^{-6}$. The discrete div-grad problem in \eqref{SL_NS_Helm} is formulated as a linear system with time-independent coefficient matrix, which is assembled once before the time loop starts. The system is solved using specialized MATLAB direct solvers for sparse matrices based on the UMFPACK library. In particular, an LUPQ factorization of the coefficient matrix is precomputed and reused at each time step, reducing the computational cost of the projection step. All matrix operators are stored in sparse format to optimize memory requirements and improve computational efficiency. For larger scale, three-dimensional problems, these solvers would need to be replaced by appropriate iterative solvers for larger scale.

\section{Numerical results}
\label{sec:results}
We present in this Section numerical results on classical benchmarks of increasing complexity that demonstrate the potential of the proposed method.
For the sake of clarity, some of the tables containing the results  are collected in the Appendix.
In all the numerical experiments we
assume that the artificial sound speed is $c = 10^4$, which is about twice the typical speed of sound in water. As a consequence, the Mach number $M$ based on the typical flow velocity value is of order $10^{-4}$ and the compressibility effects, of order $M^2$, are negligible; see, e.g. the discussion in \cite{orlando:2025}.
In all the numerical experiments we will also refer to the Courant number
and to the stability parameter for the parabolic terms, defined respectively as
 \begin{equation}
 \label{eq:courant}
     C= \frac{\Delta t \max\lVert \bm{u}\rVert}{H}, \ \ \ \ 
C_{par}= \frac{\Delta t}{{\mathrm {Re}}\, H^2}.
 \end{equation} 
It is well known that, for standard explicit discretizations, these quantities must be bounded by 1 and 1/2, respectively, in order to guarantee stability.



\begin{figure}
    \centering
\includegraphics[height=5.5cm]{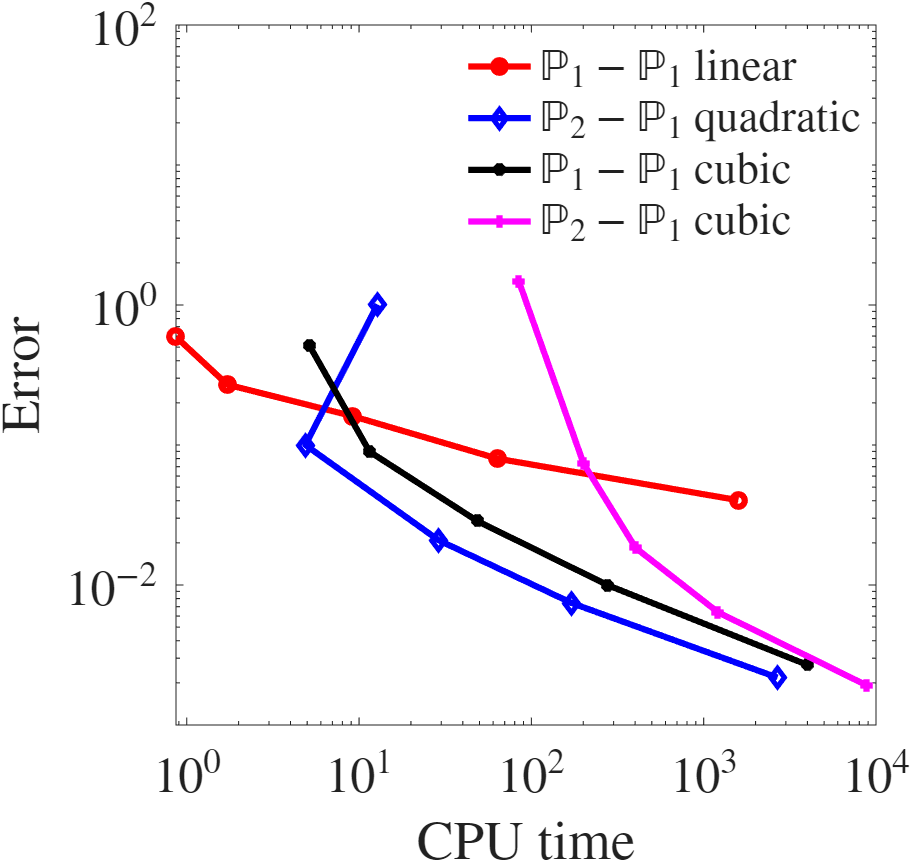}\qquad\includegraphics[height=5.5cm]{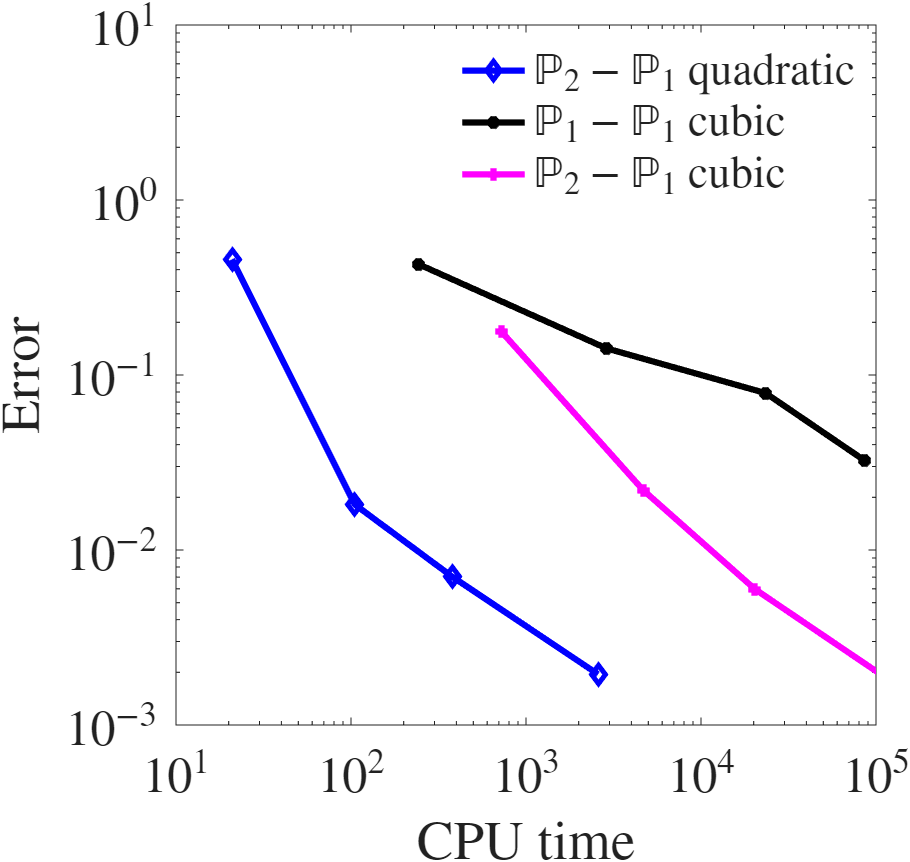}
    \caption{Left: Error vs CPU time plots for the 4 SL variants in the Taylor--Green test with periodic boundary conditions. Right: Error vs CPU time plots for the 3 most accurate SL variants in the Taylor--Green test with Dirichlet boundary conditions}
    \label{fig:effi_3}
\end{figure}

\subsection{Benchmark with analytic solution}
\label{ssec:taylorgreen}

In order to check the correctness of our implementation and to assess the convergence property of the method and of its variants, we  perform a number of numerical convergence studies on the classical Taylor--Green vortex benchmark \cite{green:1937}. The spatial domain is the box \(\Omega = \left(0,1\right)^2\). For this case, an analytical solution is available,
given in the incompressible case by:
\begin{eqnarray}
\label{eq:greentaylor}
\bm{u}(x,y, t) &=& e^{-\frac{8\pi^2t}{\mathrm {Re}}}\left(\begin{array}{c}
\cos(2\pi x)\sin(2\pi y) \\
-\sin(2\pi x)\cos(2\pi y)
\end{array} \right)  \\
p(x,y,t) &=& -\frac{1}{4}e^{-\frac{16\pi^2t}{\mathrm{Re}}}\left(\cos(4\pi x) + \cos(4\pi y)\right).
\end{eqnarray}
This periodic solution will be approximated using separately both periodic and Dirichlet boundary conditions, in order to assess any possible spurious effects due to the boundary discretization described in Section \ref{ssec:boundary}.
We consider for the Reynolds  number the value 
 $\mathrm{Re} = 10^3.$ 
  In the case of periodic boundary conditions, we perform
 convergence studies for the discretization introduced in Section
 \ref{sec:fullysl}, keeping a fixed 
 ratio $\Delta t/\Delta x$ equal to $1,\,2,\,4$ and $6$. The Courant number, defined in \eqref{eq:courant}
  takes   values approximately equal to 2.5, 5, 10, 15,
while the corresponding values of the parabolic stability parameter
are reported, together with the complete results, in Tables 
\ref{tab:re1000_per_p1_p1_lin}-\ref{tab:re1000_per_p2_p1_cub}. Notice that the values $\Delta x$ reported in the Tables are the ones assigned to ${\rm Hmax}$ in {\tt initmesh} to generate the triangulation of the mesh, and in general do not correspond to the value $H$ in \eqref{eq:courant}.
Both the $ \mathbb{P}_1-\mathbb{P}_1$ and the 
$ \mathbb{P}_2-\mathbb{P}_1$ discretizations used with the natural interpolators display the correct convergence behavior in the periodic case. Using cubic interpolation significantly reduces the error in both cases, even though it results in a less regular convergence behavior, as is often the case with SL methods.
The results are remarkably robust with respect to the Courant number value, yielding sufficient accuracy even for
Courant number values for which implicit methods would be completely inaccurate. The potential advantage of using higher order interpolation is highlighted in the left panel of Figure \ref{fig:effi_3},
where the error vs CPU time plots for the four SL variants considered  are displayed  ($ \mathbb{P}_1-\mathbb{P}_1$ with either linear or cubic interpolation and $ \mathbb{P}_2-\mathbb{P}_1$  with either quadratic or cubic interpolation) in the $C\approx 5$ case. It can be seen that, for example, $ \mathbb{P}_1-\mathbb{P}_1$ with cubic interpolation is almost as efficient as  $\mathbb{P}_2-\mathbb{P}_1$ with natural quadratic interpolant.

In the case of homogeneous Dirichlet boundary conditions, we only consider the three most accurate variants,
excluding the  $ \mathbb{P}_1-\mathbb{P}_1$ method with linear interpolation due to its inferior performance.
We perform convergence studies keeping fixed 
ratios $\Delta t/\Delta x$ equal to 1 and 2, which correspond to Courant number values of respectively $C\approx 2.5$ and $C\approx 5$,
 and to corresponding values of the parabolic stability parameter ranging from $C_{par} \approx 0.1$  to $C_{par}\approx 1.1$ for the first fixed ratio, and from $C_{par} \approx 0.2$ to $C_{par}\approx 2.4$ for the second one. For larger Courant numbers, instabilities arise, as often the case for SL methods in the presence of boundaries.  Different trajectory tracking methods could allow for larger Courant number values, see e.g. \cite{rosatti:2005},  but this development will not be considered here.
  Complete results are reported in Tables
\ref{tab:re1000_dx_P1_dbc_cubic}--\ref{tab:re1000_dx_P2_dbc_cubic}, while the corresponding  error vs CPU time plots in the case $C\approx 5$
are shown in the right panel of Figure \ref{fig:effi_3}.
It can be observed that, while the correct convergence behavior is retained in most cases, the computational cost of cubic interpolation grows excessively in the presence of boundaries. This  is related to the use of the  {\tt griddata} global interpolation function in the present preliminary implementation. Since the goal of the present work is to show the level of accuracy that the proposed method can achieve, rather than to present an optimal implementation, in the following numerical experiments we will focus exclusively on the $\mathbb{P}_2-\mathbb{P}_1$ with a natural quadratic interpolant. This  does not entail that a more efficient implementation of cubic or higher order interpolation could not be beneficial; simply, we leave the investigation of this issue for future work to be carried out with a more advanced implementation.

\subsection{Lid-driven cavity}
\label{ssec:cavity}

\begin{figure}[t!]
 \centering
\includegraphics[height=5cm]{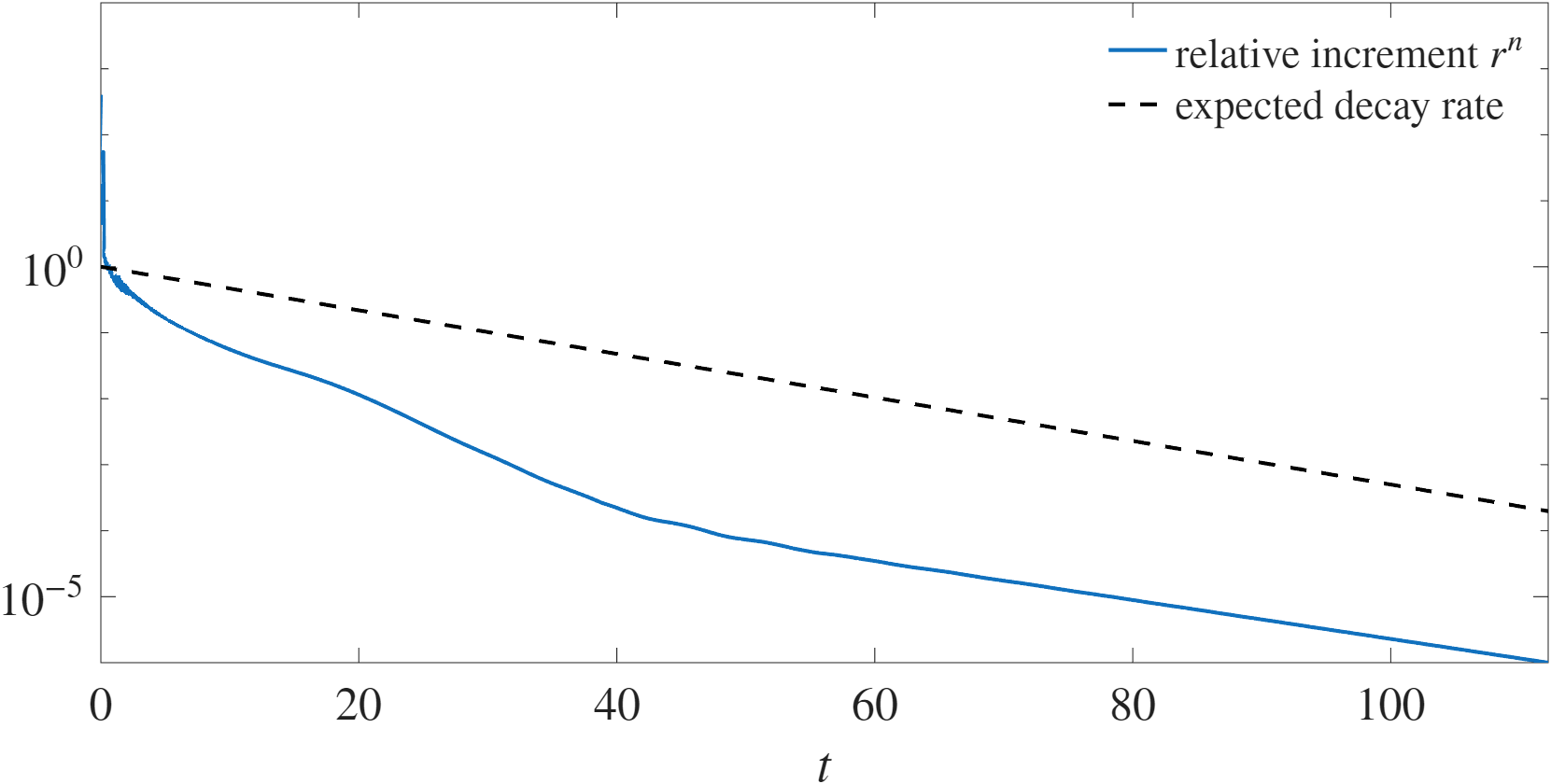}
  \caption{Lid-driven cavity, $\mathrm{Re}=1000$. Relative increment $r^n$ of \eqref{eq:steady_res} versus time (semi-logarithmic scale), compared with the slope $-0.076$ estimated in \cite{bruneau:2006}.}
  \label{fig:ldc_res}
\end{figure}

The lid-driven cavity flow is a well known benchmark for the two-dimensional incompressible Navier--Stokes equations, for which highly accurate reference solutions are available, see among many others \cite{auteri:2002, botella:1998, bruneau:2006}.
We consider the domain $\Omega=(0,1)^2$ with homogeneous Dirichlet conditions on the bottom and lateral walls and $\bm{u}=(-1,0)$ on the lid $y=1$.
We simulate the case with Reynolds number  $\mathrm{Re}=1000$, with unit lid velocity and cavity side, for which the flow is known to reach a stable steady state \cite{bruneau:2006}.
The computation starts from the fluid at rest.
The $\mathbb{P}_2$--$\mathbb{P}_1$ discretization of Section \ref{ssec:p2p1} is used on an unstructured triangular mesh generated with maximum element size set to $h=8.33\times 10^{-3}$, while for the minimum element size we have $H=5.01\times 10^{-4}$.
The resulting mesh has $N_v = 47768$ vertices, $94701$ triangles and $N_{vel} = 190236$ velocity nodes.
We then perform three simulations using the parameters shown in Table~\ref{tab:param}. 
\begin{table}[t!]
    \centering
    \begin{tabular}{|c|c|c|}
    \hline
        $\Delta t$ & $C$ & $C_{par}$ \\
         \hline
        $5.01 \times 10^{-4}$ & $1.00$ & $2.00$\\
        \hline 
         $1.00 \times 10^{-3}$ & $2.00$ & $3.99$\\
         \hline 
          $1.50 \times 10^{-3}$ & $3.00$ & $5.99$\\
         \hline
    \end{tabular}
    \caption{Lid-driven cavity, set of parameters used for the three simulations.}
    \label{tab:param}
\end{table}
The extrapolation mesh for the boundary conditions is set to have element size equal to $\Delta_{ex}=\sqrt{\Delta t}$, so it changes with every set of parameters. As a stopping criterion, following \cite{bruneau:2006} we monitor the 
quantity
\begin{equation}\label{eq:steady_res}
  r^{n+1}=\frac{\|\bm{u}^{n+1}-\bm{u}^{n}\|_\infty}{\Delta t\,\|\bm{u}^{n+1}\|_\infty} \approx
\frac{\left\|\frac{\partial \bm{u}}{\partial t}\right\|_\infty}{\|\bm{u}\|_\infty}. \nonumber
\end{equation}
We consider that the  steady state has been reached when $r^{n}<10^{-6}$ over $5$ consecutive iterations, and this happens in our simulations around $T\approx 112$.
After an initial transient, $r^n$ decays exponentially with rate $\approx0.076$, as we can see in Figure~\ref{fig:ldc_res}, in good agreement with the first Lyapunov exponent $0.076$ computed in \cite{bruneau:2006} for $\mathrm{Re}=1000$.

\begin{figure}[htbp]
  \centering
\includegraphics[height = 5.5cm]{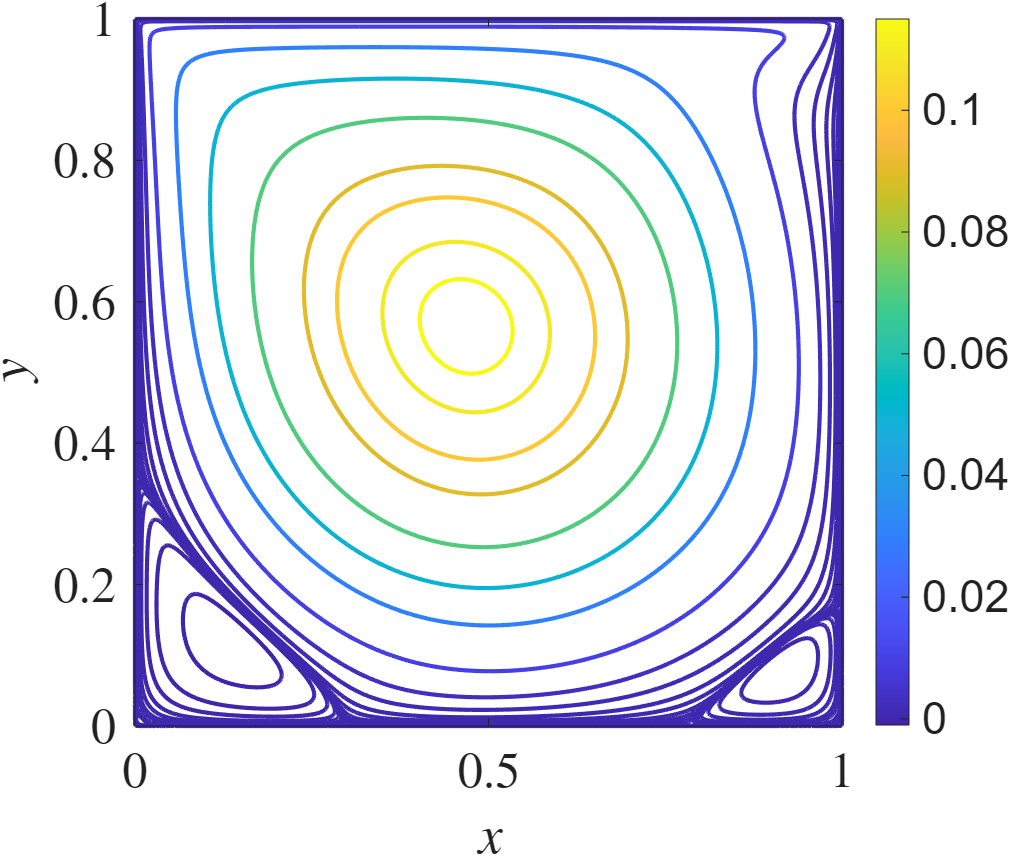}
\quad\includegraphics[height = 5.5cm]{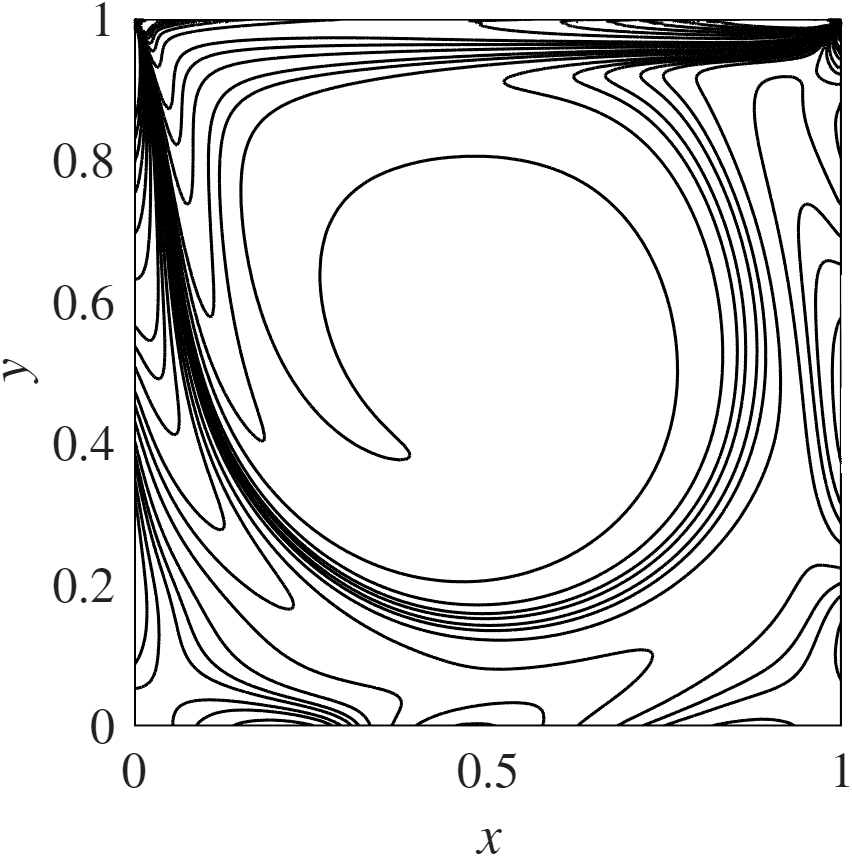}
  \caption{Lid-driven cavity, $\mathrm{Re}=1000$, Courant number $C=3$: streamfunction (left) and vorticity (right) contours at steady state, with the isoline values of \cite{bruneau:2006}.}
  \label{fig:ldc_psi}
\end{figure}

The streamfunction and vorticity contours in steady state are shown in Figure \ref{fig:ldc_psi}, using the same isoline values as in \cite{bruneau:2006}.
All the main flow structures are correctly reproduced: the primary vortex, the two secondary vortices in the lower corners and the tertiary vortex in the lower left corner.
The streamfunction is obtained by solving $-\Delta\psi=\omega$ with homogeneous Dirichlet conditions, where $\omega=\partial_x v-\partial_y u$ is obtained from the $\mathbb{P}_2$ representation of the velocity field.
Notice that the velocity is discontinuous at the two upper corners, so that the vorticity and the pressure are singular there and pointwise errors do not decrease near the corners under mesh refinement, as discussed, e.g., in  \cite{botella:1998,bruneau:2006}.  Therefore, a more quantitative comparison will be performed based on the values computed away from the corners.

\begin{figure}[t!]
  \centering
  \includegraphics[height = 5.5cm]{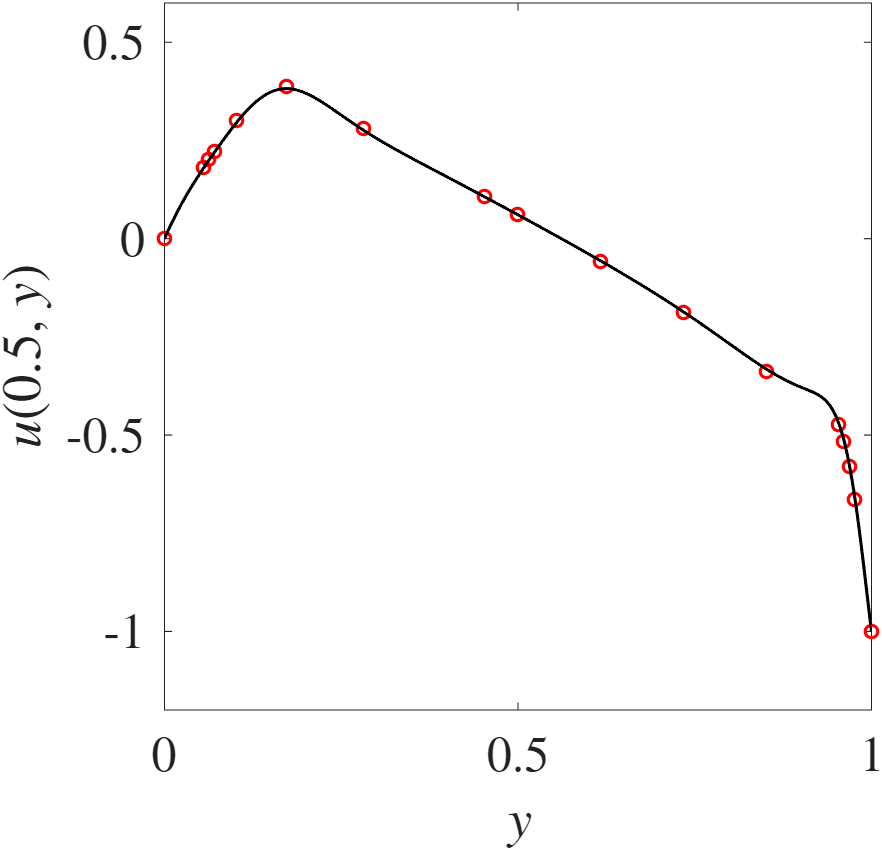}\qquad\includegraphics[height = 5.5cm]{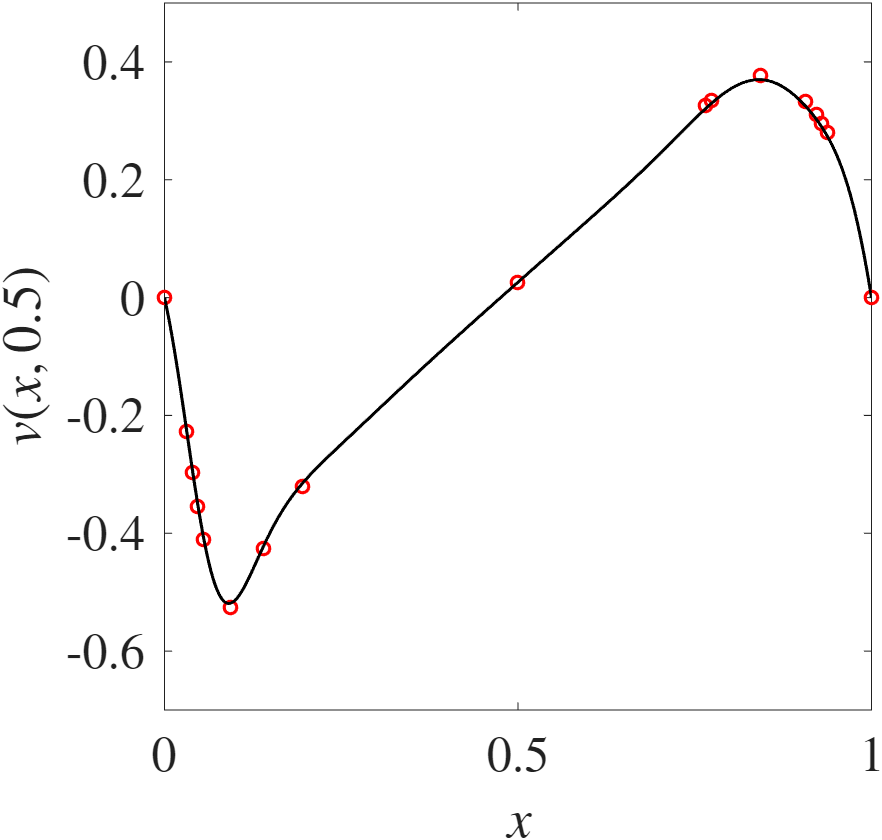}
  \caption{Lid-driven cavity, $\mathrm{Re}=1000$, $C=3$: $u$ along $x=1/2$ (left) and $v$ along $y=1/2$ (right). Solid line: present method; symbols: reference values of \cite{botella:1998}.}
  \label{fig:ldc_profiles}
\end{figure}

\begin{figure}[h!]
    \centering
    \includegraphics[height = 5.5cm]{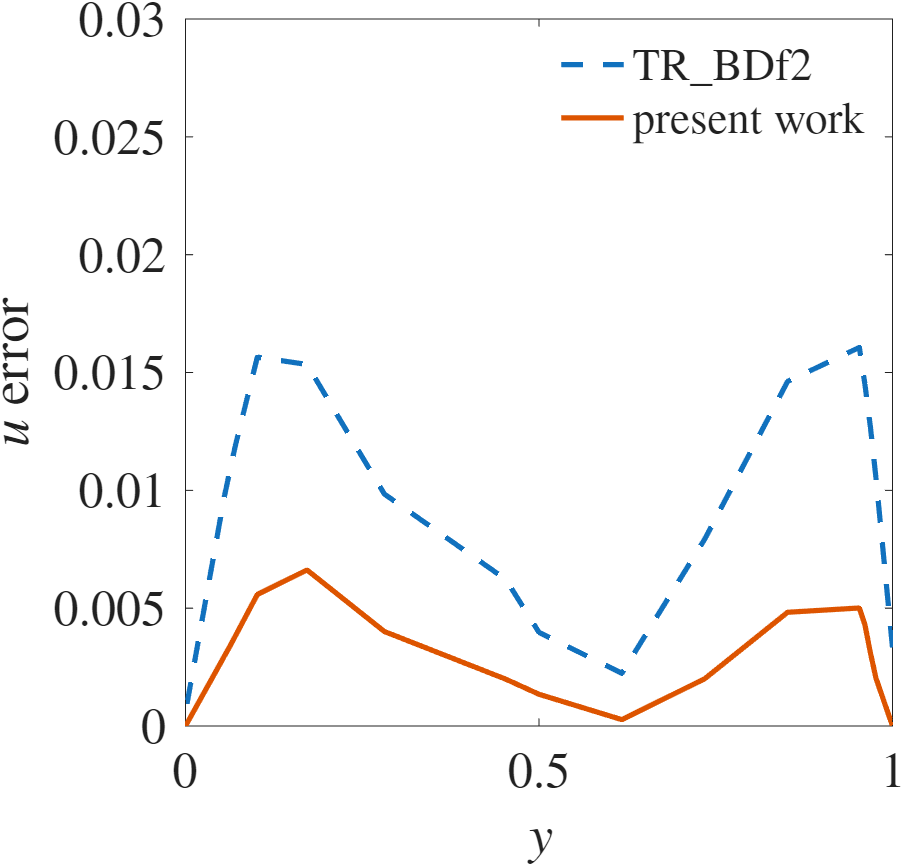}\qquad\includegraphics[height = 5.5cm]{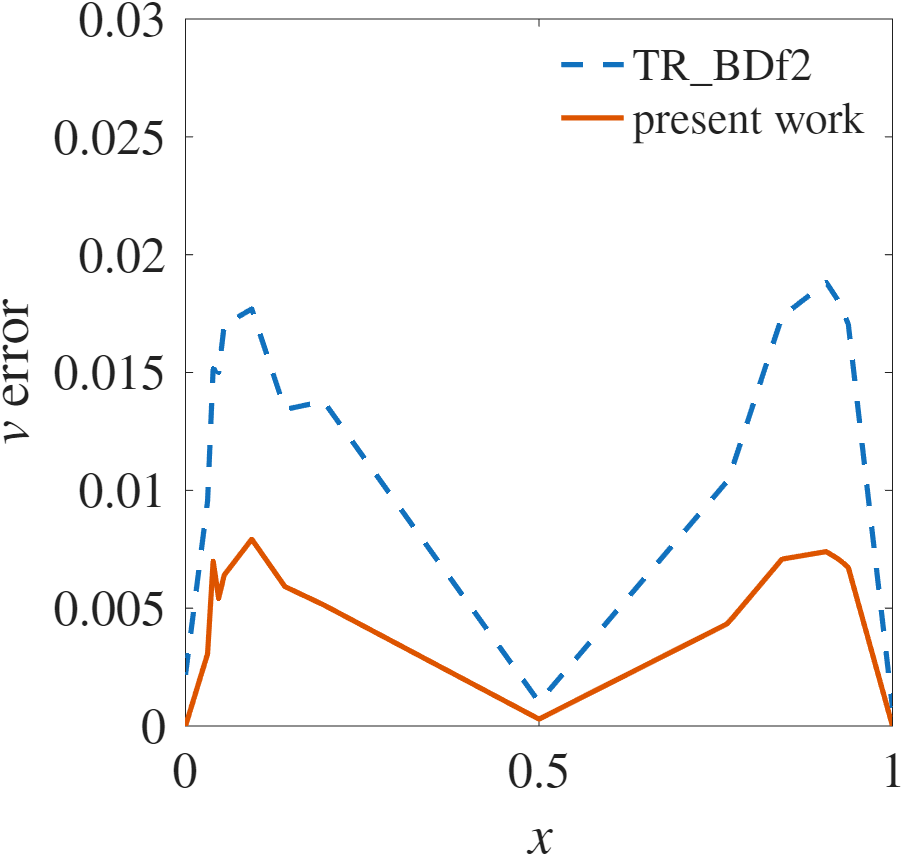}
    \caption{Comparison with the method proposed in \cite{orlando:2022a}. Left: absolute error on the component $u$ of the velocity with respect to the reference solution values in \cite{botella:1998}. Right: absolute error on the component $v$ of the velocity with respect to the reference solution values in \cite{botella:1998}.}
    \label{fig:confr_bdf}
\end{figure}

\begin{figure}[h!]
    \centering
    \includegraphics[height = 5.5cm]{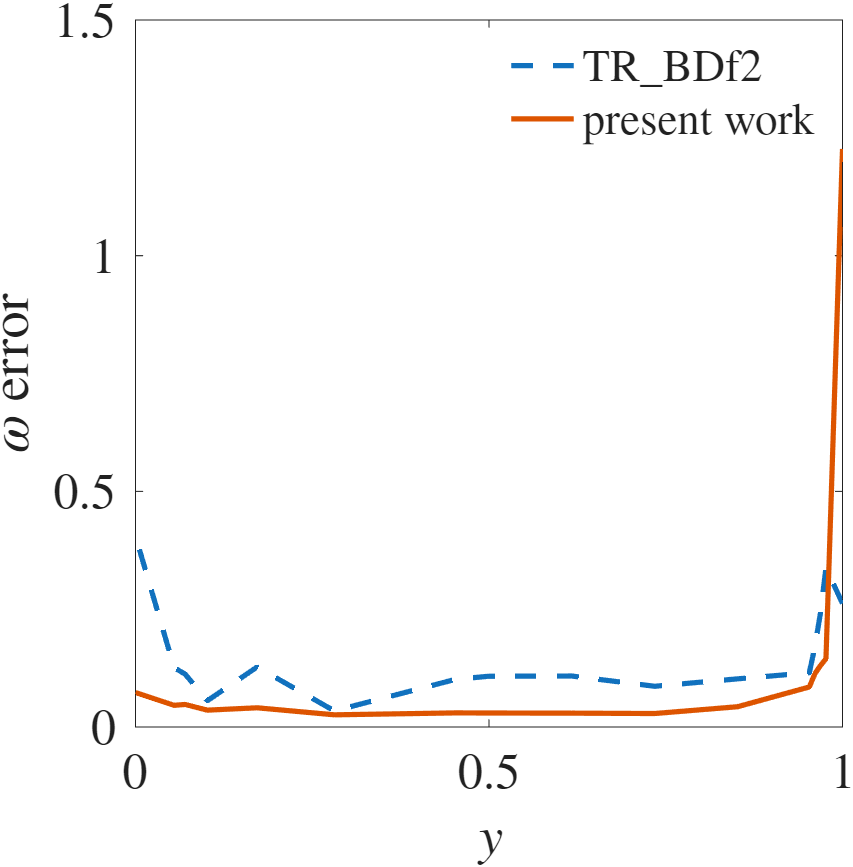}\qquad\includegraphics[height = 5.5cm]{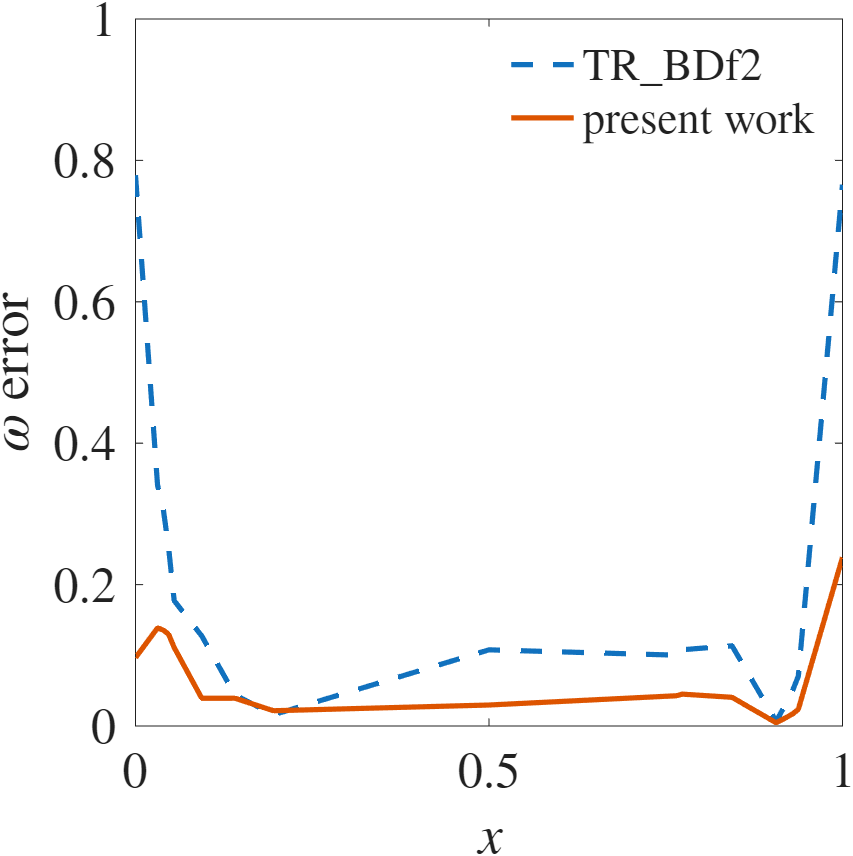}
    \caption{Comparison with the method proposed in \cite{orlando:2022a}. Left: absolute error of the vorticity along the vertical centerline with respect to the reference solution values in \cite{botella:1998}. Right: absolute error on the vorticity along the horizontal centerline with respect to the reference solution values in \cite{botella:1998}.}
    \label{fig:confr_bdf_vort}
\end{figure}

 Figure \ref{fig:ldc_profiles} shows the horizontal velocity $u$ along the vertical centerline $x=1/2$ and the vertical velocity $v$ along the horizontal centerline $y=1/2$, together with the reference values of \cite{botella:1998}.
Table~\ref{tab:ldc_velocities} shows the extremal values of the velocities along the centerlines of the cavity for the three different values of the Courant number $C, $ compared with the reference values in \cite{botella:1998}, while Table~\ref{tab:ldc_vortices} reports the intensity of the primary vortex, the lower secondary vortices and the lower left tertiary vortex. We report the values of the extrema of the streamfunction, their locations, and the vorticity at the same points compared with the spectral solution of \cite{botella:1998} on a $N\times N$ grid with $N=160$, and the finite difference solution of \cite{bruneau:2006} on a $N\times N$ grid, with $N=256$ (when available).
The maximum of the streamfunction is approximated with a relative error of $1.43\times 10^{-2}$, the vorticity at the center of the primary vortex with a relative error of $1.51\times 10^{-2}$, and the location of the primary vortex is within one element size of the reference value. The errors are comparable with those obtained in 
\cite{orlando:2022a}, which
used a spatial $\mathbb{Q}_2-\mathbb{Q}_1 $ 
DG discretization on a mesh
with approximately 147.000 velocity nodes and a second order implicit discretization with a time step value corresponding to a Courant number value of 1.3. Figures \ref{fig:confr_bdf} and \ref{fig:confr_bdf_vort} show a comparison between the scheme in \cite{orlando:2022a} and the present work, respectively for the velocity components at the vertical and horizontal centerlines (Figure \ref{fig:confr_bdf}) and for the vorticity at the vertical and horizontal centerlines (Figure \ref{fig:confr_bdf_vort}). The blue dashed line refers to the scheme in \cite{orlando:2022a} with $H = 1/128$, $C \approx 1.3$, and $C_{par} =  0.17$, while the orange line refers to the present scheme with $H=5.01\times 10^{-4}$, $C = 3$, and $C_{par} \approx 5.99$. It is remarkable that, for the method proposed in this paper, increasing the time step to much larger Courant number values has minimal impact on the quality of the results, highlighting the optimal efficiency of the SL approach. In fact, regardless of the value of the Courant number, each time step takes the same amount of time. But, for $C=1$ the required number of time steps to reach the stationary state is $N_T^{(1)} = 224109$, for $C = 2$ it is $N_T^{(2)} = 111938$, while for $C = 3$ it is $N_T^{(3)} = 74759$. Notice that $N_T^{(1)}/N_T^{(2)} = 2.00$, and $N_T^{(1)}/N_T^{(3)} = 3.00$, as expected, which means that the simulation with Courant number equal to $2$ is twice as fast as the one with Courant $1$, while the one with Courant equal to $3$ is three times as fast.
\begin{table}[t!]
  \centering
  \begin{tabular}{|l|c|c|c|c|c| c|}
    \hline 
    & $u_{\max}$ & $y_{\max}$ & $v_{\max}$ & $x_{\max}$ & $v_{\min}$ & $x_{\min}$ \\
 \hline 
    Present,   $C=1$            & $0.3819$ & $0.1721$ & $0.3699$ & $0.8410$ & $-0.5189$ & $0.0909$\\
    \hline 
     Present, $C=2$            & $0.3818$ & $0.1722$ & $0.3698$ & $0.8409$ & $-0.5189$ & $0.0909$\\
     \hline 
      Present,   $C=3$            & $0.3820$ & $0.1723$ & $0.3699$ & $0.8408$ & $-0.5191$ & $0.0909$\\
      \hline 
      \cite{botella:1998}   & $0.3886$ & $0.1717$ & $0.3769$ & $0.8422$ & $-0.5271$ & $0.0908$\\    
  \hline 
  \end{tabular}
  \caption{Lid-driven cavity, $\mathrm{Re}=1000$: extrema of the velocity at the centerline of the cavity.}
  \label{tab:ldc_velocities}
\end{table}

\begin{figure}[t!]
  \centering
  \includegraphics[height = 5.5cm]{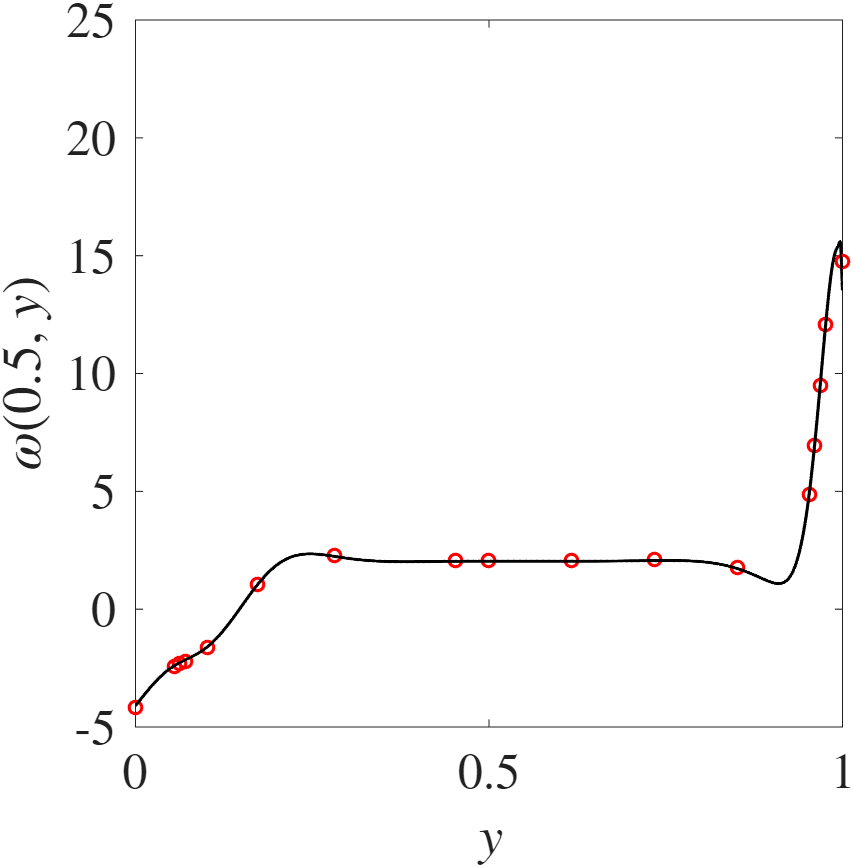}\qquad\includegraphics[height = 5.5cm]{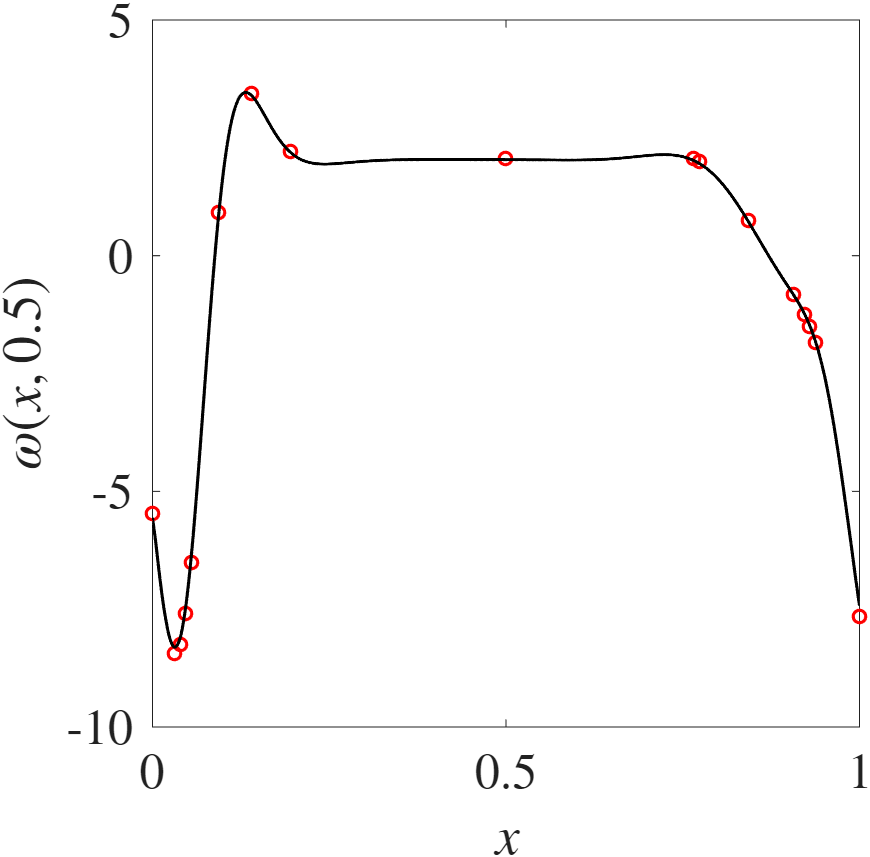}
  \caption{Lid-driven cavity, $\mathrm{Re}=1000$,  $C=3$: $\omega$ along $x=1/2$ (left) and $\omega$ along $y=1/2$ (right). Solid line: present method; symbols: reference values of \cite{botella:1998}.}
  \label{fig:ldc_profiles_vort}
\end{figure}

\begin{table}[t!]
  \centering
  \begin{tabular}{|l|l|c|c|c|c|}
    \hline 
    & & $\psi$ & $\omega$ & $x$ & $y$\\
    \hline 
    Primary vortex
      & Present, $C=1$           & $0.1172$ & $2.0366$ & $0.4686$ & $0.5655$ \\
      \cline{2-6} 
      & Present, $C=2$           & $0.1172$ & $2.0364$ & $0.4686$ & $0.5656$\\
      \cline{2-6} 
      & Present, $C=3$          & $0.1172$ & $2.0385$ & $0.4685$& $0.5656$\\
      \cline{2-6} 
      & \cite{botella:1998}, $N=160$   & $0.1189$ & $2.0678$ & $0.4692$ & $0.5652$\\
      \cline{2-6} 
      & \cite{bruneau:2006}, $N=256$   & $0.1189$   & $2.0674$   & $0.4688$ & $0.5654$\\
\hline 
    Left secondary vortex
      & Present, $C=1$           & $-1.6602 \times 10^{-3}$ & $-1.0765$ & $0.1349$ & $0.1116$\\
      \cline{2-6} 
      & Present, $C=2$           & $-1.6607\times 10^{-3}$ & $-1.0777$ & $0.1349$ & $0.1116$\\
      \cline{2-6} 
      & Present, $C=3$           & $-1.6580\times 10^{-3}$ & $-1.0769$ & $0.1348$ & $0.1116$\\
     \cline{2-6} 
      & \cite{botella:1998}, $N=160$   & $-1.7297\times 10^{-3}$ & $-1.1098$ & $0.1360$ & $0.1118$\\
      \cline{2-6} 
      & \cite{bruneau:2006}, $N=256$   & $-1.7219\times 10^{-3}$   & $-1.1345$   & $0.1367$ & $0.1133$\\
      \hline 
    Right secondary vortex
      & Present, $C=1$           & $-2.1939\times 10^{-4}$ & $-0.3377$ & $0.9172$ & $0.0776$\\
      \cline{2-6} 
      & Present, $C=2$           & $-2.1875\times 10^{-4}$ & $-0.3372$ & $0.9172$ & $0.0775$\\
      \cline{2-6} 
      & Present, $C=3$           & $-2.1839\times 10^{-4}$ & $-0.3370$ & $0.9172$ & $0.0775$\\
      \cline{2-6} 
      & \cite{botella:1998}, $N=160$   & $-2.3345\times 10^{-4}$ & $-0.3523$ & $0.9167$ & $0.0781$\\
  \hline 
    Left tertiary vortex
      & Present, $C=1$           & $4.7580\times 10^{-8}$ & $-$ & $0.0077$ & $0.0078$\\
      \cline{2-6} 
      & Present, $C=2$           & $5.5782 \times 10^{-8}$ & $-$ & $0.0080$ & $0.0077$\\
      \cline{2-6} 
      & Present, $C=3$           & $6.8392\times 10^{-8}$ & $-$ & $0.0086$ & $0.0076$\\
      \cline{2-6} 
      & \cite{botella:1998}, $N=160$   & $5.0394\times 10^{-8}$ & $-$ & $0.0077$ & $0.0077$\\
    \hline 
  \end{tabular}
  \caption{Lid-driven cavity, $\mathrm{Re}=1000$: extrema of the streamfunction, vorticity at the same point and location.}
  \label{tab:ldc_vortices}
\end{table}

\subsection{Flow around a cylinder}
\label{ssec:cylinder}

\begin{figure}[t!]
    \centering
\includegraphics[width=0.8\textwidth]{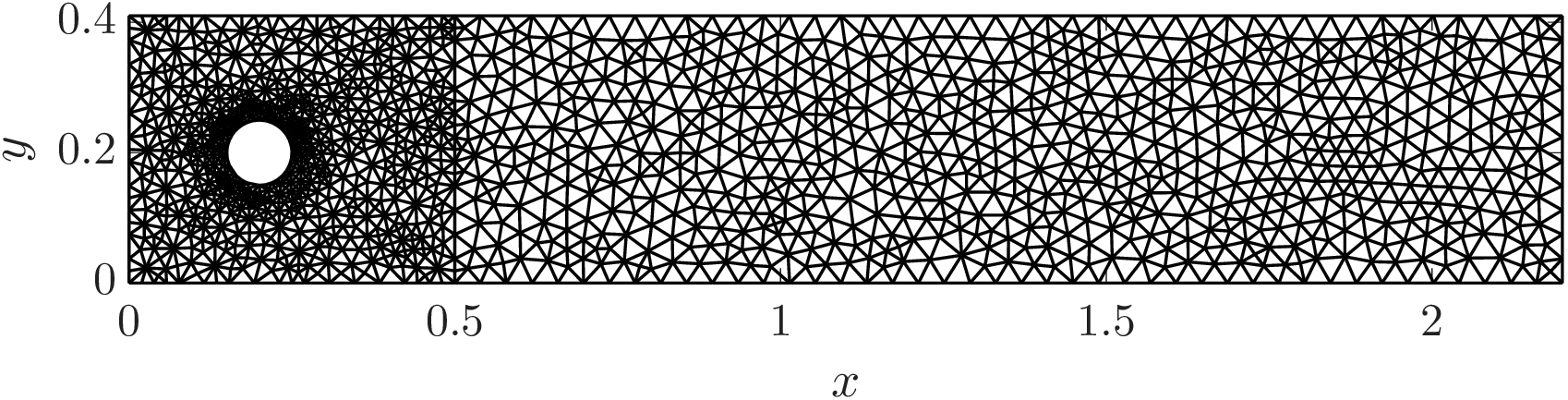}
    \caption{Flow around a cylinder, numerical discretization of the domain.}
    \label{fig:mesh_cyl}
\end{figure}

\begin{figure}[t!]
    \centering
\includegraphics[width=0.8\linewidth]{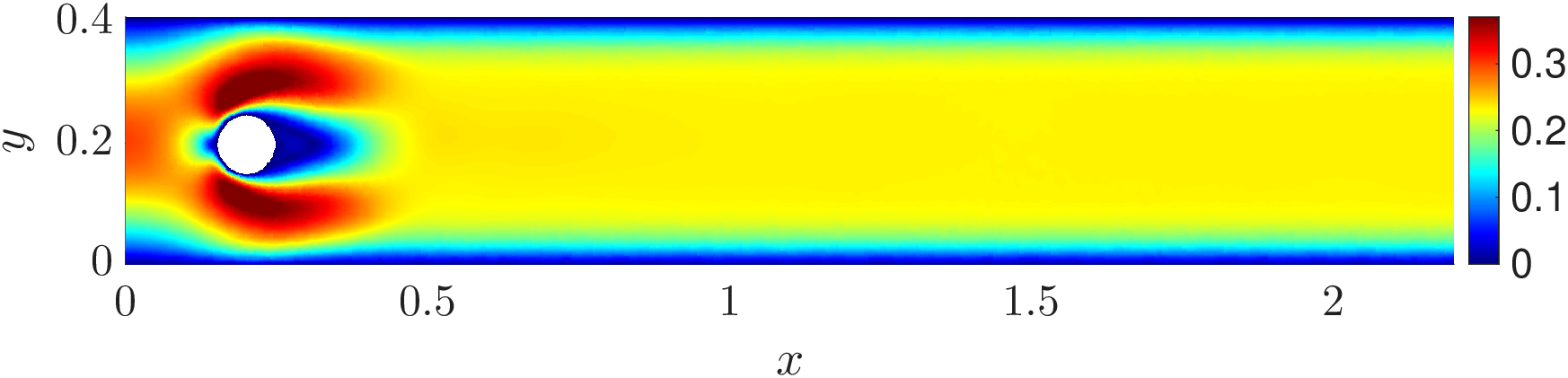}
\includegraphics[width=0.8\linewidth]{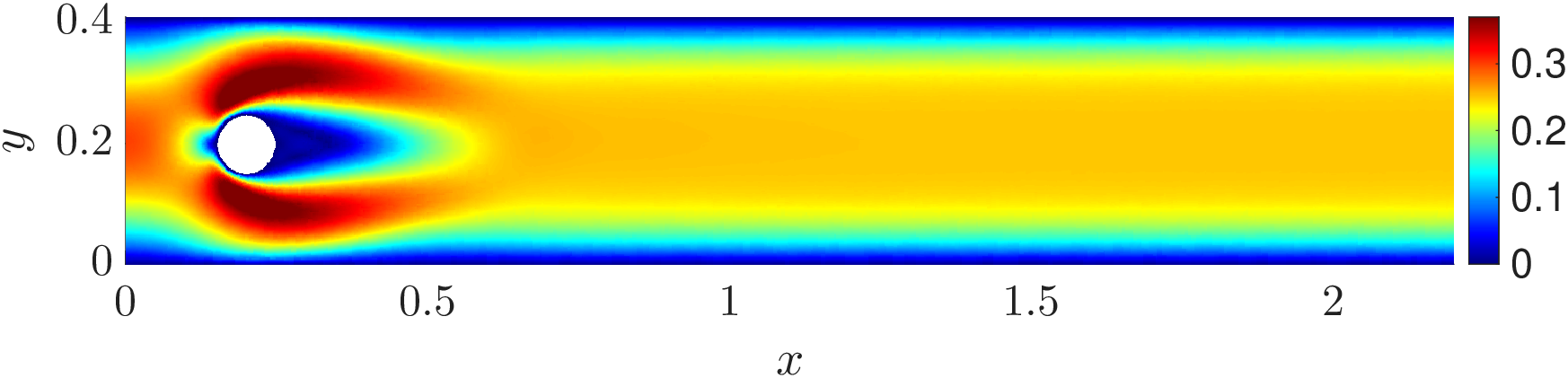}
\includegraphics[width=0.8\linewidth]{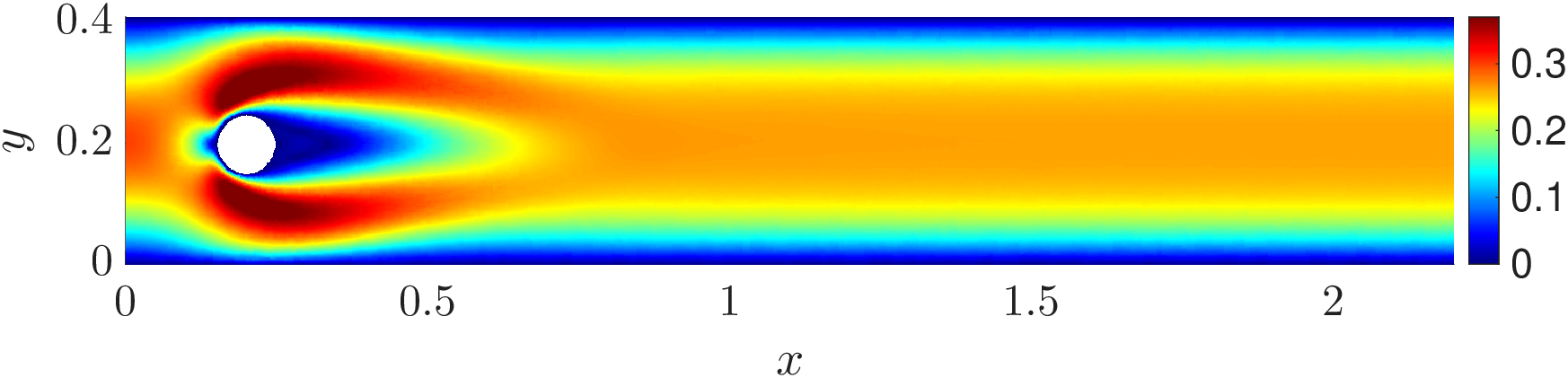}
\includegraphics[width=0.8\linewidth]{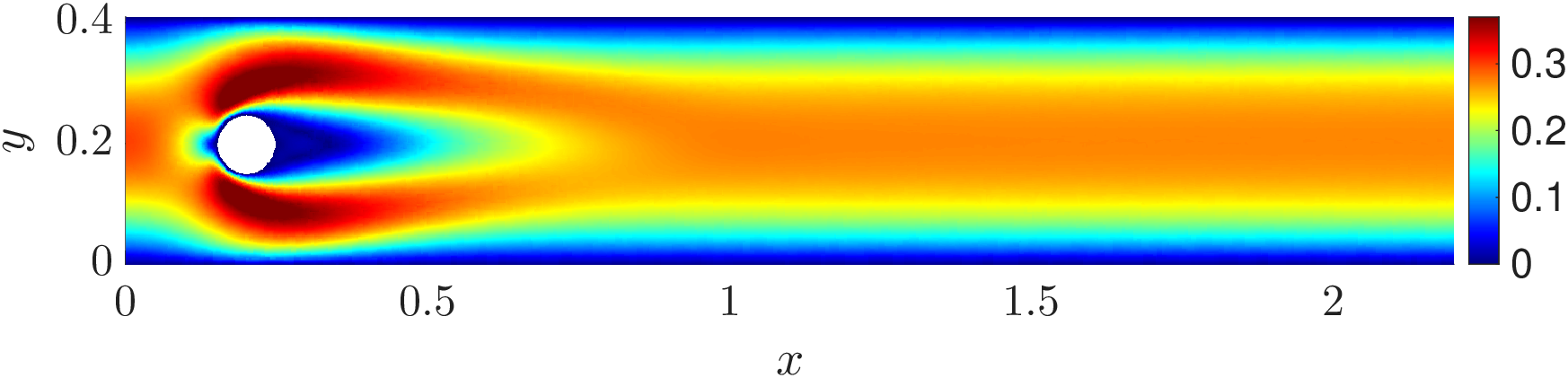}
    \caption{Reynolds $20$: evolution of the norm of the velocity at times $T=0.75,\,1.5,\,2.25,\,3$.}
    \label{fig:re20n}
\end{figure}

\begin{figure}[t!]
    \centering
\includegraphics[width=0.8\linewidth]{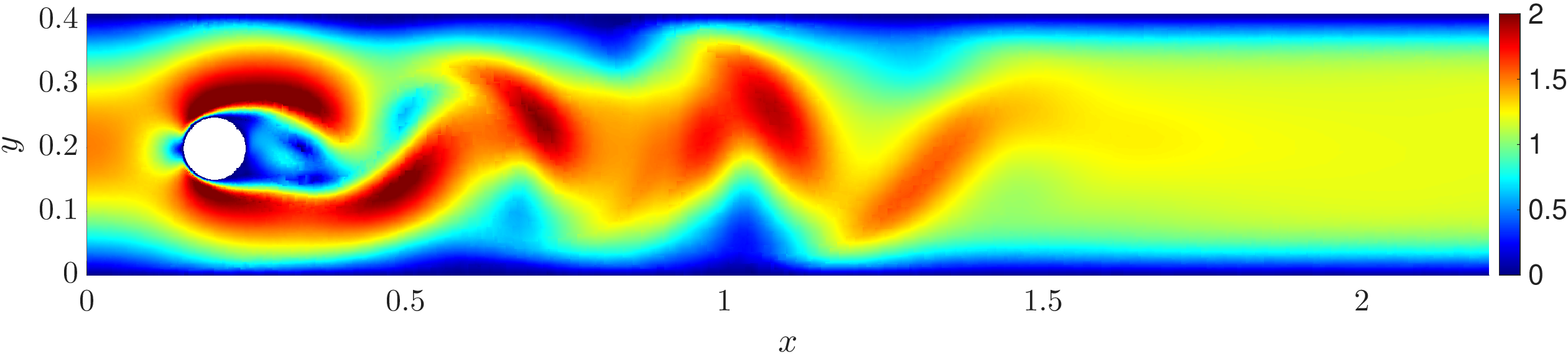}
\includegraphics[width=0.8\linewidth]{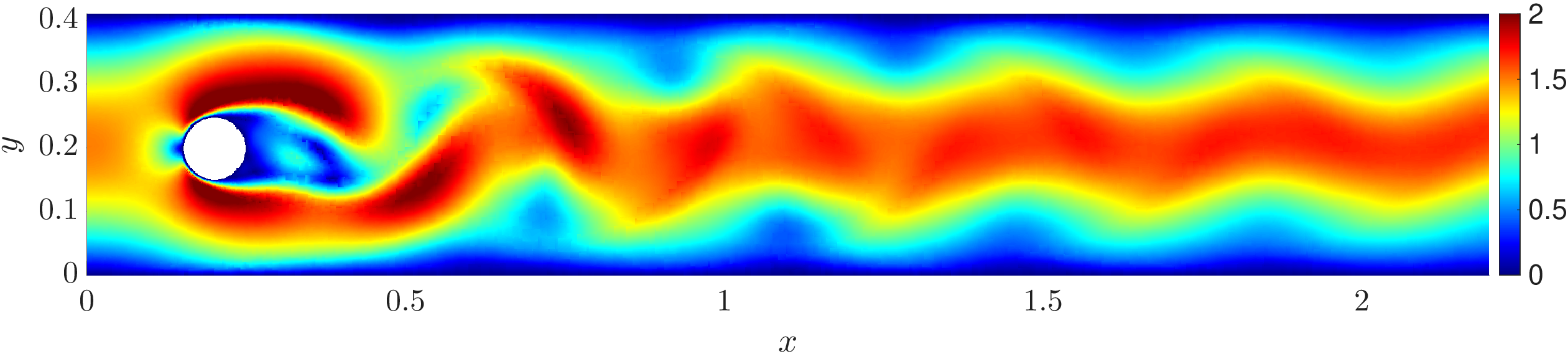}
\includegraphics[width=0.8\linewidth]{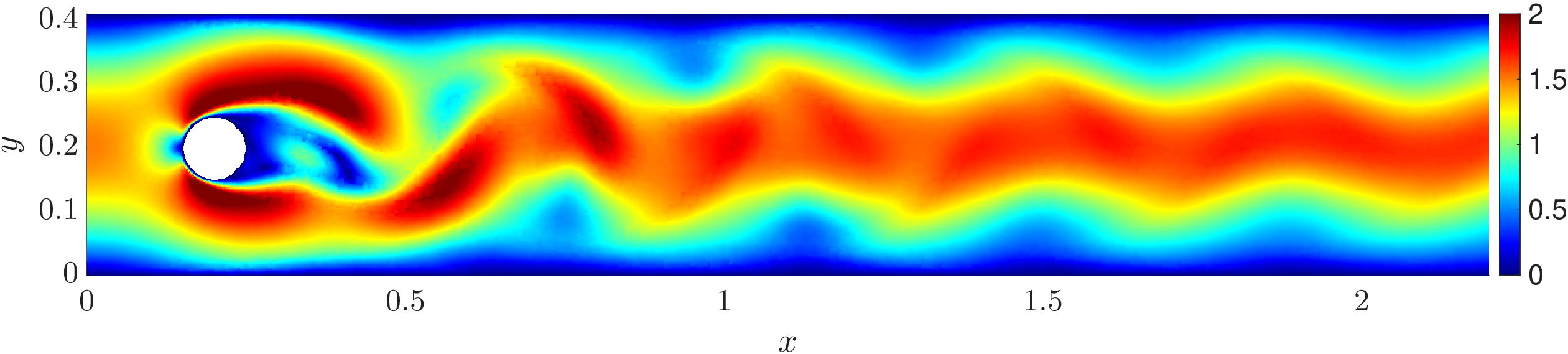}
\includegraphics[width=0.8\linewidth]{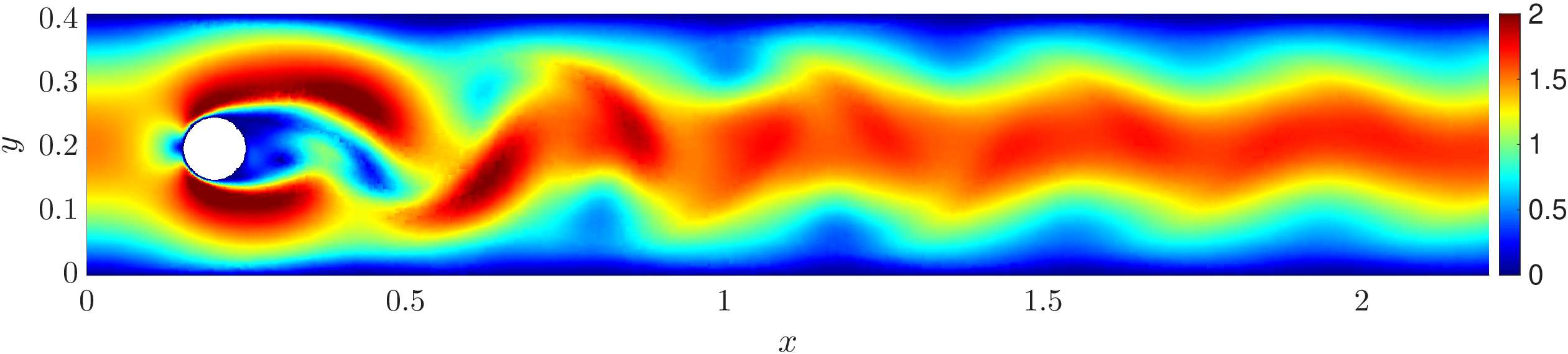}
    \caption{Reynolds $100$: evolution of the norm of the velocity at times $T=1,\, 3,\,5,\, 8$.}
    \label{fig:re100n}
\end{figure}

For the flow around the cylinder, the configuration presented in \cite{schaefer:1996} and already studied in \cite{bonaventura:2020a} was considered. Only for this test,
in order to be coherent with the literature benchmark,
the equations have been considered in dimensional variables,
assuming a kinematic viscosity value of $\nu = 10^{-3} \textrm{m}^2\textrm{s}^{-1}. $ 
The computational domain consists of a rectangular channel  $\Omega$ of height $H = 0.41 \ \textrm{m}$ 
and length $L = 2.2 \ \textrm{m}, $  
with a circular hole of diameter $D = 0.1\ \textrm{m}$ placed close to the cylinder axis. 
At the inflow boundary, a parabolic normal velocity profile
 $u_{in} = 4U_mx_2(H - x_2)/H^2 \ \textrm{m} \textrm{s}^{-1}$ is imposed, while a homogeneous Dirichlet
condition is imposed on the  upper and lower part of the boundary and on the obstacle boundary. On the outflow part of the right boundary, we impose homogeneous Neumann conditions for the velocity, implemented by projecting characteristic feet that leave through $x = 2.2$ back into the domain, and we have homogeneous Dirichlet boundary conditions for the pressure.
The Reynolds number for this problem is defined as
$\mathrm{Re} = 2U_{m} D/{3\nu}$ and the mesh is shown in
 Figure \ref{fig:mesh_cyl}. 
 Two different tests were carried out. In the first, a value $U_m = 0.3 \, \textrm{m}\textrm{s}^{-1}$ was considered,
 which yields $\mathrm{Re} = 20$, for which a steady flow is observed.
 In the other test,   $U_m = 1.5 \, \textrm{m}\textrm{s}^{-1}$ was considered, which yields $\mathrm{Re} = 100$, for which an unsteady flow is observed. 
\begin{table}[t!]
  \centering
  \begin{tabular}{|c|c|c|c|c|}
\hline 
    $h$ & $H$ & $C$ & $C_{par}$ & $\Delta P$ \\
    \hline 
     $5.06 \times 10^{-2}$ & $1.44 \times 10^{-3}$ & $0.41$ & $0.70$ & $0.1171$ \\
     \cline{3-5}
     & 
     & $0.81$  & $1.39$ & $0.1152$\\
     \cline{3-5}
     & 
     & $1.21$  & $2.09$ & $0.1119$\\
     \cline{3-5}
     & 
     & $1.62$  & $2.78$ & $0.1126$ \\
     \cline{3-5}
     & 
     & $2.02$  & $3.48$ & $0.1125$ \\
     \cline{3-5}
     & 
     & $1.62$  & $2.78$ & $0.1136$ \\
     \cline{3-5}
     & 
     & $2.83$  & $4.87$ & $0.1138$ \\
     \cline{3-5}
     & 
     & $3.24$  & $5.56$ & $0.1137$ \\
   \hline 
     $2.56 \times 10^{-2}$ & $1.53 \times 10^{-3}$ & $0.41$ & $0.97$ & $0.1177$ \\
     \cline{3-5}
     & 
     & $0.81$  & $1.95$ & $0.1166$\\
     \cline{3-5} 
     & 
     & $1.22$  & $2.92$& $0.1151$\\
     \cline{3-5}
     & 
     & $1.61$ & $3.89$ & $0.1128$ \\
     \cline{3-5}
     & 
     & $2.01$ & $4.86$ & $0.1133$ \\
     \cline{3-5}
     & 
     & $2.42$ & $5.83$ & $0.1138$ \\
     \cline{3-5}
     & 
     & $2.82$ & $6.81$ & $0.1134$ \\
     \cline{3-5}
     & 
     & $3.24$ & $7.78$ & $0.1133$ \\
     \hline 
  \end{tabular}
  \caption{Flow around a cylinder, $\mathrm{Re}=20$: grid properties, Courant number, parabolic stability and values of the pressure drop.}
  \label{tab:cyl_Re20}
\end{table}
\begin{table}[t!]
  \centering
  \begin{tabular}{|c|c|c|c|c|c|}
    \hline 
    $h$ & $H$ & $C$ & $C_{par}$ & $\Delta P$ &$\mathrm{St}$\\
    \hline
     $5.06 \times 10^{-2}$
     &  $1.44 \times 10^{-3}$ 
     & $2.22$ & $0.70$ & $2.5322$ & $0.3052$\\
     \cline{3-6}
     & 
     & $4.43$  & $1.39$ & $2.3627$ & $0.3130$\\
     \cline{3-6}
     & 
     & $6.66$  & $2.09$ & $2.3616$ & $0.3120$\\
     \hline 
     $2.56 \times 10^{-2}$ & $1.03 \times 10^{-3}$ & $2.18$ & $0.97$ & $2.4812$ & $0.3046$\\
     \cline{3-6}
     & 
     & $4.41$  & $1.95$ & $2.4940$ & $0.3047$\\
     \cline{3-6}
     & 
     & $6.64$  & $2.92$ & $2.4992$ & $0.3040$\\
    \hline 
  \end{tabular}
  \caption{Flow around a cylinder, $\mathrm{Re}=100$: grid properties, Courant number, parabolic stability and values of the pressure drop and of the Strouhal number.}
  \label{tab:cyl_Re100}
\end{table}
In Figures \ref{fig:re20n} and  \ref{fig:re100n}, respectively, the  time evolution of the norm of the numerical solution $\mathbf{u}$ is shown at time $T = 0.75,\,1.5,\,2.25,\,3$ for the case $\mathrm{Re}=20$ and at times $T = 1,\,3,\,5,\,8$ for the case $\mathrm{Re}=100$. Figure \ref{fig:re20n} shows the stationary regime reached by the velocity $\mathbf{u}$ in the case $\mathrm{Re}=20$. Figure \ref{fig:re100n} shows instead the vortex shedding in the case $\mathrm{Re}=100.$  
We compute the pressure drop $\Delta P = P_A - P_B$ between two points $A = \left( 0.15, 0.2 \right)$ and $B = \left( 0.25, 0.2\right)$ on the front and back of the cylinder, respectively, %
and compare it  with reference values taken from \cite{feng:2005}, and report the values for both Reynolds numbers in Tables \ref{tab:cyl_Re20} and \ref{tab:cyl_Re100}.
For the case $\mathrm{Re}=20$,   the reference pressure drop is $\Delta P_{ref} =  0.1175$, while for the case $\mathrm{Re}=100$  it is $\Delta P_{ref}=  2.4800$. 
For the setting $\mathrm{Re}=100$,
we also report the computed values of the Strouhal number, which is defined as 
\begin{equation}
\label{eq:strouhal}
\mathrm{St}=\frac{Df}{U_m},
\end{equation}
where $f$ is the vortex shedding frequency.
The reference value given in \cite{feng:2005}
for the Strouhal number is $0.3030$.



\pagebreak

\section{Conclusions}
\label{sec:conclu}
We have extended  previous results already presented in
\cite{bonaventura:2020a}, \cite{bonaventura:2018}, showing
that
both advective and diffusive terms in the  Navier--Stokes equations
can be successfully treated in SL fashion.
This allowed us to obtain 
an unconditionally stable method,    which only requires
the solution of a single algebraic system in the discrete pressure unknown 
at each time step. 
The weakly compressible Navier--Stokes equations were employed,
 considering a speed of sound  of $10^4 $  $\textrm{ms}^{-1},$ which 
accurately  describes water flow in standard conditions.

As highlighted by the results of several numerical experiments,
the proposed technique   solves accurately and efficiently the  Navier--Stokes equations for constant density fluids, achieving an accuracy comparable with that of standard  implicit time discretization techniques, but maintaining
similar error levels also for time step values for which implicit time discretization methods would entail a substantial error increase.

The proposed method was presented on two-dimensional triangular meshes, but it can be extended in a conceptually straightforward way to three-dimensional cases and to hexahedral meshes, applying adequate techniques for the approximation of the characteristic lines \cite{cacace:2022} and iterative solvers. In particular, the application of these techniques could be especially beneficial in the context of high order spatial discretizations, see e.g. \cite{orlando:2022a}, in whose context high Courant numbers are easily reached due to the large number of quadrature nodes present in each element. Furthermore, even though only laminar, constant viscosity cases were treated here, the generalization to turbulent regimes by including 
spatially variable eddy viscosity  can be carried out using the 
approaches outlined in \cite{bonaventura:2014}.


\section*{Acknowledgments}

E. C., E. C. and R.F. are members of INdAM -- Gruppo Nazionale di Calcolo Scientifico, which has provided partial support for this work. L.B.  was partially supported by the ESCAPE-2 project, European Union’s Horizon 2020 Research and Innovation Programme (Grant Agreement No. 800897). Elisa Calzola acknowledges the support provided by the project titled “Tackling Complexity: Advanced Numerical Approaches for Multiscale Systems with Uncertainties - ADAMUS,” funded by the Ministry of Universities and Research pursuant to Ministerial Decree No. 1236 of August 1, 2023 - Fondo Italiano per la Scienza - Bando FIS2, CUP F53C25000210001, project code FIS-2023-01334. The authors  thank Stefano Micheletti for sharing some of the MATLAB codes used in the implementation of the proposed method and Giuseppe Orlando for providing original data from reference \cite{orlando:2022a} for comparison purposes.
The authors declare that no AI tool was employed in the preparation of this paper.
\newpage
\pagebreak
\appendix

\section{Complete numerical results in the Taylor--Green test}

\begin{table}[!ht]
    \centering
    \begin{tabular}{|c|c|c|c|c|c|c|c| }
    \hline
    \multicolumn{8}{|c|}{$\Delta t = \Delta x$}\\
    \hline
       $\Delta x$  & $C$ & $C_{par}$ & $E_2$ & $p_2$ & $E_\infty$ & $p_\infty$ & clock time $[s]$ \\
       \hline
       $1.00\times 10^{-1}$ & $1.90$ & $0.04$ & $6.40\times 10^{-1}$ & $-$ & $8.00\times 10^{-1}$ & $-$ & $7.19 \times 10^{-1}$  \\ 
        \hline
        $5.00\times 10^{-2}$ & $2.46$ & $0.12$ & $3.91\times 10^{-1}$ & $0.71$ & $4.81\times 10^{-1}$ & $0.73$ & $2.52$   \\
        \hline
        $2.50\times 10^{-2}$ & $2.57$ & $0.26$ & $2.53 \times 10^{-1}$ & $0.63$ & $3.03\times 10^{-1}$ & $0.67$ & $1.53 \times 10^{1}$ \\
        \hline
        $1.25\times 10^{-2}$ & $2.54$ & $0.52$ & $1.35 \times 10^{-1}$ & $0.91$ & $1.54\times 10^{-1}$ & $0.98$ & $1.14 \times 10^{2}$ \\
        \hline
        $6.25\times 10^{-3}$ & $2.73$ & $1.19$ & $6.98 \times 10^{-2}$ & $0.95$ & $8.02\times 10^{-2}$ & $0.94$ & $2.10 \times 10^{3}$ \\
        \hline
    \multicolumn{8}{|c|}{$\Delta t = 2\Delta x$}\\
    \hline
       $\Delta x$  & $C$ & $C_{par}$ & $E_2$ & $p_2$ & $E_\infty$ & $p_\infty$ & clock time $[s]$ \\
       \hline
       $1.00\times 10^{-1}$ & $3.80$ & $0.07$ & $4.86\times 10^{-1}$ & $-$ & $5.92\times 10^{-1}$ & $-$ & $8.66\times 10^{-1}$ \\ 
       \hline
        $5.00\times 10^{-2}$ & $4.93$ & $0.24$ &$1.98\times 10^{-1}$ & $1.30$ & $2.70\times 10^{-1}$ & $1.13$ & $1.72$  \\
        \hline
        $2.50\times 10^{-2}$ & $5.13$ & $0.53$ & $1.27 \times 10^{-1}$ & $0.64$ & $1.61\times 10^{-1}$ & $0.75$ & $9.12$  \\
        \hline
        $1.25\times 10^{-2}$ & $5.09$ & $1.04$ & $6.77 \times 10^{-2}$ & $0.91$ & $7.99\times 10^{-2}$ & $1.01$ & $6.36\times 10^{1}$ \\
        \hline
        $6.25\times 10^{-3}$ & $5.46$ & $2.39$ & $3.39 \times 10^{-2}$ & $1.00$ & $4.03\times 10^{-2}$ & $0.99$ & $1.59 \times 10^{3}$  \\
        \hline
    \multicolumn{8}{|c|}{$\Delta t = 4\Delta x$}\\
    \hline
       $\Delta x$  & $C$ & $C_{par}$ & $E_2$ & $p_2$ & $E_\infty$ & $p_\infty$ & clock time $[s]$ \\
       \hline
       $1.00\times 10^{-1}$ & $7.60$ & $0.14$ & $9.39\times 10^{-1}$ & $-$ & $1.32$ & $-$ & $2.71$ \\ 
       \hline
        $5.00\times 10^{-2}$ & $9.86$ & $0.49$ & $2.17\times 10^{-1}$ & $2.11$ & $3.88\times 10^{-1}$ & $1.77$ & $2.81 $ \\
        \hline
        $2.50\times 10^{-2}$ & $10.26$ & $1.05$ & $5.03\times 10^{-2}$ & $2.11$ & $7.31\times 10^{-2}$ & $2.41$ & $6.27$  \\
        \hline
        $1.25\times 10^{-2}$ & $10.17$ & $2.07$ & $3.12\times 10^{-2}$ & $0.69$ & $3.99\times 10^{-2}$ & $0.87$ & $3.66 \times 10^{1}$  \\
        \hline
        $6.25\times 10^{-3}$ & $10.92$ & $4.77$ & $1.63\times 10^{-2}$ & $0.94$ & $2.03\times 10^{-2}$ & $0.97$ & $8.38\times 10^{2}$ \\
        \hline
       \multicolumn{8}{|c|}{$\Delta t = 6\Delta x$}\\
       \hline
       $\Delta x$  & $C$ & $C_{par}$ & $E_2$ & $p_2$ & $E_\infty$ & $p_\infty$ & clock time  $[s]$ \\
       \hline
       $1.00\times 10^{-1}$ & $11.40$ & $0.22$ & $8.83\times 10^{-1}$ & $-$ & $1.36$ & $-$ & $1.82$ \\ 
       \hline
        $5.00\times 10^{-2}$ & $14.79$ & $0.73$ & $7.69\times 10^{-1}$ & $0.20$ & $1.24$ & $0.13$ & $1.03 \times 10^1$ \\
       \hline
        $2.50\times 10^{-2}$ & $15.39$ & $1.58$ & $1.41\times 10^{-1}$ & $2.44$ & $3.54\times 10^{-1}$ & $1.81$ & $8.45$ \\
        \hline
        $1.25\times 10^{-2}$ & $15.26$ & $3.11$ & $1.57\times 10^{-2}$ & $3.17$ & $2.27\times 10^{-2}$ & $3.96$ & $5.88\times 10^{1}$ \\
        \hline
        $6.25\times 10^{-3}$ & $16.39$ & $7.16$ & $9.47\times 10^{-3}$ & $0.73$ & $1.20\times 10^{-2}$ & $0.92$ & $6.20\times 10^{2}$ \\
        \hline
    \end{tabular}
    \caption{Taylor--Green test with periodic b.c., $\mathbb{P}_1-\mathbb{P}_1$  with linear interpolation for the SL method.}
    \label{tab:re1000_per_p1_p1_lin}
\end{table}

\pagebreak

\begin{table}[!ht]
    \centering
    \begin{tabular}{|c|c|c|c|c|c|c|c|}
     \hline
       \multicolumn{8}{|c|}{$\Delta t = \Delta x$}\\
       \hline  
       $\Delta x$ & $C$ & $C_{par}$ & $E_2$ & $p_2$ & $E_\infty$ & $p_\infty$ & clock time $[s]$ \\
       \hline
       $1.00\times 10^{-1}$ & $1.90$ & $0.04$ & $1.77\times 10^{-1}$ & $-$ & $3.24\times 10^{-1}$ & $-$ & $2.29$\\ 
        \hline
        $5.00\times 10^{-2}$ & $2.46$ & $0.12$ & $2.38\times 10^{-2}$ & $2.89$ & $4.94\times 10^{-2}$ & $2.71$ & $6.13$  \\
        \hline
        $2.50\times 10^{-2}$ & $2.57$ & $0.26$ & $7.61\times 10^{-3}$ & $1.65$ & $1.61\times 10^{-2}$ & $1.62$ & $4.33\times 10^{1}$ \\
        \hline
        $1.25\times 10^{-2}$ & $2.54$ & $0.52$ & $3.32\times 10^{-3}$ & $1.20$ & $8.18\times 10^{-3}$ & $0.98$ & $2.93\times 10^{2}$  \\
        \hline
        $6.25\times 10^{-3}$ & $2.73$ & $1.19$ & $1.17\times 10^{-3}$ & $1.50$ & $2.70\times 10^{-3}$ & $1.60$ & $4.24\times 10^{3}$ \\
     \hline
       \multicolumn{8}{|c|}{$\Delta t = 2\Delta x$}\\
       \hline  
       $\Delta x$ & $C$ & $C_{par}$ & $E_2$ & $p_2$ & $E_\infty$ & $p_\infty$ & clock time  $[s]$ \\
       \hline
       $1.00\times 10^{-1}$ & $3.80$ & $0.07$ & $5.83\times 10^{-1}$ & $-$ & $1.01$ & $-$ & $1.28\times 10^1$ \\ 
       \hline
        $5.00\times 10^{-2}$ & $4.93$ & $0.24$ & $4.14\times 10^{-2}$ & $3.82$ & $1.00\times 10^{-1}$  & $3.34$ & $4.88$\\
        \hline
        $2.50\times 10^{-2}$ & $5.13$ & $0.53$ & $1.05\times 10^{-2}$ & $1.98$ & $2.09\times 10^{-2}$ & $2.26$ & $2.89\times 10^{1}$ \\
        \hline
        $1.25\times 10^{-2}$ & $5.09$ & $1.04$ & $2.82\times 10^{-3}$ & $1.90$ & $7.42\times 10^{-3}$ & $1.49$ & $1.72\times 10^{2}$ \\
        \hline
        $6.25\times 10^{-3}$ & $5.46$ & $2.39$ & $1.15\times 10^{-3}$ & $1.29$ & $2.18\times 10^{-3}$ & $1.77$ & $2.68\times 10^{3}$ \\
     \hline
       \multicolumn{8}{|c|}{$\Delta t = 4\Delta x$}\\
       \hline  
       $\Delta x$  & $C$ & $C_{par}$ & $E_2$ & $p_2$ & $E_\infty$ & $p_\infty$ & clock time $[s]$ \\
       \hline
       $1.00\times 10^{-1}$ & $7.60$ & $0.14$ & $1.14$ & $-$ & $2.50$ & $-$ & $6.66$  \\ 
       \hline
        $5.00\times 10^{-2}$ & $9.86$ & $0.49$ & $2.86\times 10^{-1}$ & $1.99$ & $7.32\times 10^{-1}$ & $1.77$ & $4.08\times 10^1$  \\
        \hline
        $2.50\times 10^{-2}$ & $10.26$ & $1.05$ & $2.64\times 10^{-2}$ & $3.44$ & $7.50\times 10^{-2}$ & $3.29$ & $2.91\times 10^1$  \\
        \hline
        $1.25\times 10^{-2}$ & $10.17$ & $2.07$ & $3.88\times 10^{-3}$ & $2.77$ & $8.79\times 10^{-3}$ & $3.09$ & $1.22\times 10^{2}$ \\
        \hline
        $6.25\times 10^{-3}$ & $10.92$ & $4.77$ & $1.37\times 10^{-3}$ & $1.50$ & $3.16\times 10^{-3}$ & $1.48$ & $1.59\times 10^{3}$  \\
  \hline
       \multicolumn{8}{|c|}{$\Delta t = 6\Delta x$}\\
       \hline  
       $\Delta x$  & $C$ & $C_{par}$ & $E_2$ & $p_2$ & $E_\infty$ & $p_\infty$ & clock time  $[s]$ \\
       \hline
       $1.00\times 10^{-1}$ & $11.40$ & $0.22$ & $1.24$ & $-$ & $2.90$ & $-$ & $3.85$  \\ 
       \hline
        $5.00\times 10^{-2}$ & $14.79$ & $0.73$ & $7.90\times 10^{-1}$ & $0.65$ & $1.67$ & $0.80$ & $2.69\times 10^1$  \\
       \hline
        $2.50\times 10^{-2}$ & $15.39$ & $1.58$ & $3.24\times 10^{-1}$ & $1.29$ & $1.15$ & $0.54$ & $2.41\times 10^2$ \\
        \hline
        $1.25\times 10^{-2}$ & $15.26$ & $3.11$ & $7.67\times 10^{-3}$ & $5.40$ & $1.65\times 10^{-2}$ & $6.12$ & $1.05\times 10^{2}$ \\
        \hline
        $6.25\times 10^{-3}$ & $16.39$ & $7.16$ & $2.18\times 10^{-3}$ & $1.81$ & $5.12\times 10^{-3}$ & $1.69$ & $1.02\times 10^{3}$ \\
        \hline
   
    \end{tabular}
    \caption{Taylor--Green test with periodic b.c., $\mathbb{P}_2-\mathbb{P}_1$  with quadratic interpolation for the SL method.
    }
    \label{tab:re1000_per_p2_p1_quad}
\end{table}

\pagebreak

\begin{table}[!ht]
    \centering
    \begin{tabular}{|c|c|c|c|c|c|c|c|}
     \hline
       \multicolumn{8}{|c|}{$\Delta t = \Delta x$}\\
       \hline  
       $\Delta x$ & $C$ & $C_{par}$ & $E_2$ & $p_2$ & $E_\infty$ & $p_\infty$ & clock time  $[s]$ \\
       \hline
       $1.00\times 10^{-1}$ & $1.90$ & $0.04$ & $2.25\times 10^{-1}$ & $-$ & $3.21\times 10^{-1}$ & $-$ & $4.49$\\ 
        \hline
        $5.00\times 10^{-2}$ & $2.46$ & $0.12$ & $3.28\times 10^{-2}$ & $2.78$ & $6.38\times 10^{-2}$ & $2.33$ & $2.54\times 10^1$  \\
        \hline
        $2.50\times 10^{-2}$ & $2.57$ & $0.26$ & $2.35 \times 10^{-2}$ & $0.48$ & $3.42\times 10^{-2}$ & $0.90$ & $7.91\times 10^{1}$  \\
        \hline
        $1.25\times 10^{-2}$ & $2.54$ & $0.52$ & $9.57\times 10^{-3}$ & $1.30$ & $2.30\times 10^{-2}$ & $0.57$ & $8.48\times 10^{2}$ \\
        \hline
        $6.25\times 10^{-3}$ & $2.73$ & $1.19$ & $6.75\times 10^{-3}$ & $0.50$ & $9.91\times 10^{-3}$ & $1.21$ & $4.16\times 10^{3}$ \\
 \hline
       \multicolumn{8}{|c|}{$\Delta t = 2\Delta x$}\\
       \hline  
       $\Delta x$  & $C$ & $C_{par}$ & $E_2$ & $p_2$ & $E_\infty$ & $p_\infty$ & clock time  $[s]$ \\
       \hline
       $1.00\times 10^{-1}$ & $3.80$ & $0.07$ & $3.64\times 10^{-1}$ & $-$ & $5.11\times 10^{-1}$ & $-$ & $5.16$ \\ 
       \hline
        $5.00\times 10^{-2}$ & $4.93$ & $0.24$ & $4.19\times 10^{-2}$ & $3.11$ & $8.97\times 10^{-2}$  & $2.51$ & $1.15\times 10^1$ \\
        \hline
        $2.50\times 10^{-2}$ & $5.13$ & $0.53$ & $1.47\times 10^{-2}$ & $1.51$ & $2.87\times 10^{-2}$ & $1.64$ & $4.84\times 10^1$ \\
        \hline
        $1.25\times 10^{-2}$ & $5.09$ & $1.04$ & $5.75\times 10^{-3}$ & $1.35$ & $9.96\times 10^{-3}$ & $1.53$ & $2.78\times 10^{2}$\\
        \hline
        $6.25\times 10^{-3}$ & $5.46$ & $2.39$ & $1.10\times 10^{-3}$ & $2.39$ & $2.69\times 10^{-3}$ & $1.89$ & $3.99\times 10^{3}$ \\
       \hline
       \multicolumn{8}{|c|}{$\Delta t = 4\Delta x$}\\
       \hline  
       $\Delta x$ & $C$ & $C_{par}$ & $E_2$ & $p_2$ & $E_\infty$ & $p_\infty$ & clock time $[s]$ \\
       \hline
       $1.00\times 10^{-1}$ & $7.60$ & $0.14$ & $9.21\times 10^{-1}$ & $-$ & $1.51$ & $-$ & $1.05\times 10^1$ \\ 
       \hline
        $5.00\times 10^{-2}$ & $9.86$ & $0.49$ & $1.90\times 10^{-1}$ & $2.28$ & $3.45\times 10^{-1}$ & $2.13$ & $2.35\times 10^1$ \\
        \hline
        $2.50\times 10^{-2}$ & $10.26$ & $1.05$ & $2.65\times 10^{-2}$ & $2.84$ & $5.76\times 10^{-2}$ & $2.58$ & $3.89\times 10^1$ \\
        \hline
        $1.25\times 10^{-2}$ & $10.17$ & $2.07$ & $3.16\times 10^{-3}$ & $3.07$ & $6.61\times 10^{-3}$ & $3.12$ & $2.12\times 10^{2}$ \\
        \hline
        $6.25\times 10^{-3}$ & $10.92$ & $4.77$ & $9.58\times 10^{-4}$ & $1.72$ & $2.38\times 10^{-3}$ & $1.47$ & $2.36\times 10^{3}$ \\
       \hline
       \multicolumn{8}{|c|}{$\Delta t = 6\Delta x$}\\
       \hline  
       $\Delta x$  & $C$ & $C_{par}$ & $E_2$ & $p_2$ & $E_\infty$ & $p_\infty$ & clock time  $[s]$\\
       \hline
       $1.00\times 10^{-1}$ & $11.40$ & $0.22$ & $8.21\times 10^{-1}$ & $-$ & $1.34$ & $-$ & $6.53$ \\ 
       \hline
        $5.00\times 10^{-2}$ & $14.79$ & $0.73$ & $7.00\times 10^{-1}$ & $0.23$ & $1.21$ & $0.15$ & $4.59\times 10^1$\\
       \hline
        $2.50\times 10^{-2}$ & $15.39$ & $1.58$ & $1.54\times 10^{-1}$ & $2.18$ & $4.24\times 10^{-1}$ & $1.51$ & $6.18\times 10^1$  \\
        \hline
        $1.25\times 10^{-2}$ & $15.26$ & $3.11$ & $7.00\times 10^{-3}$ & $4.46$ & $1.41\times 10^{-2}$ & $4.91$ & $1.82\times 10^{2}$  \\
        \hline
        $6.25\times 10^{-3}$ & $16.39$ & $7.16$ & $1.97\times 10^{-3}$ & $1.83$ & $3.88\times 10^{-3}$ & $1.86$ & $2.25\times 10^{2}$  \\
        \hline
    \end{tabular}
    \caption{Taylor--Green test with periodic b.c., $\mathbb{P}_1-\mathbb{P}_1$  with cubic interpolation for the SL method.
    }
    \label{tab:re1000_per_p1_p1_cub}
\end{table}

\pagebreak

\begin{table}[!ht]
    \centering
    \begin{tabular}{|c|c|c|c|c|c|c|c|}
    \hline
       \multicolumn{8}{|c|}{$\Delta t = \Delta x$}\\
       \hline 
       $\Delta x$ & $C$ & $C_{par}$ & $E_2$ & $p_2$ & $E_\infty$ & $p_\infty$ & clock time $[s]$ \\
       \hline
       $1.00\times 10^{-1}$ & $1.90$ & $0.04$ & $1.57\times 10^{-1}$ & $-$ & $3.48\times 10^{-1}$ & $-$ & $2.26\times 10^1$\\ 
        \hline
        $5.00\times 10^{-2}$ & $2.46$ & $0.12$ & $2.86\times 10^{-2}$ & $2.46$ & $5.13\times 10^{-2}$ & $2.76$ & $1.03\times 10^2$  \\
        \hline
        $2.50\times 10^{-2}$ & $2.57$ & $0.26$ & $1.12\times 10^{-2}$ & $1.35$ & $1.80\times 10^{-2}$ & $1.51$ & $5.00\times 10^{2}$ \\
        \hline
        $1.25\times 10^{-2}$ & $2.54$ & $0.52$ & $1.89\times 10^{-3}$ & $2.57$ & $4.71\times 10^{-3}$ & $1.94$ & $1.79\times 10^{3}$  \\
        \hline
        $6.25\times 10^{-3}$ & $2.73$ & $1.19$ & $1.26\times 10^{-3}$ & $0.59$ & $1.99\times 10^{-3}$ & $1.24$ & $1.72\times 10^{4}$ \\
        \hline
       \multicolumn{8}{|c|}{$\Delta t = 2\Delta x$}\\
       \hline
       $\Delta x$ & $C$ & $C_{par}$ & $E_2$ & $p_2$ & $E_\infty$ & $p_\infty$ & clock time $[s]$ \\
       \hline
       $1.00\times 10^{-1}$ & $3.80$ & $0.07$ & $6.03\times 10^{-1}$ & $-$ & $1.47$ & $-$ & $8.47\times 10^1$ \\ 
       \hline
        $5.00\times 10^{-2}$ & $4.93$ & $0.24$ & $3.48\times 10^{-2}$ & $4.12$ & $7.35\times 10^{-2}$  & $4.33$ & $2.01\times 10^2$\\
        \hline
        $2.50\times 10^{-2}$ & $5.13$ & $0.53$ & $7.89\times 10^{-3}$ & $2.14$ & $1.84\times 10^{-2}$ & $2.00$ & $4.03\times 10^{2}$ \\
        \hline
        $1.25\times 10^{-2}$ & $5.09$ & $1.04$ & $2.55\times 10^{-3}$ & $1.63$ & $6.39\times 10^{-3}$ & $1.52$ & $1.21\times 10^{3}$ \\
        \hline
        $6.25\times 10^{-3}$ & $5.46$ & $2.39$ & $9.80\times 10^{-4}$ & $1.38$ & $1.92\times 10^{-3}$ & $1.73$ & $8.83\times 10^{3}$ \\
        \hline
       \multicolumn{8}{|c|}{$\Delta t = 4\Delta x$}\\
       \hline 
    $\Delta x$  & $C$ & $C_{par}$ & $E_2$ & $p_2$ & $E_\infty$ & $p_\infty$ & clock time $[s]$ \\
       \hline
       $1.00\times 10^{-1}$ & $7.60$ & $0.14$ & $1.04$ & $-$ & $1.70$ & $-$ & $4.33\times 10^1$  \\ 
       \hline
        $5.00\times 10^{-2}$ & $9.86$ & $0.49$ & $3.21\times 10^{-1}$ & $1.69$ & $9.14\times 10^{-1}$ & $0.89$ & $5.01\times 10^2$  \\
        \hline
        $2.50\times 10^{-2}$ & $10.26$ & $1.05$ & $2.94\times 10^{-2}$ & $3.45$ & $9.47\times 10^{-2}$ & $3.27$ & $3.05\times 10^2$  \\
        \hline
        $1.25\times 10^{-2}$ & $10.17$ & $2.07$ & $3.46\times 10^{-3}$ & $3.09$ & $7.99\times 10^{-3}$ & $3.57$ & $1.33\times 10^{3}$ \\
        \hline
        $6.25\times 10^{-3}$ & $10.92$ & $4.77$ & $1.04\times 10^{-3}$ & $1.73$ & $2.79\times 10^{-3}$ & $1.52$ & $5.67\times 10^{3}$  \\
        \hline
       \multicolumn{8}{|c|}{$\Delta t = 6\Delta x$}\\
       \hline 
       $\Delta x$  & $C$ & $C_{par}$ & $E_2$ & $p_2$ & $E_\infty$ & $p_\infty$ & clock time  $[s]$ \\
       \hline
       $1.00\times 10^{-1}$ & $11.40$ & $0.22$ & $1.09$ & $-$ & $1.95$ & $-$ & $2.54\times 10^1$  \\ 
       \hline
        $5.00\times 10^{-2}$ & $14.79$ & $0.73$ & $7.71\times 10^{-1}$ & $0.50$ & $1.72$ & $0.18$ & $2.23\times 10^2$  \\
       \hline
        $2.50\times 10^{-2}$ & $15.39$ & $1.58$ & $2.45\times 10^{-1}$ & $1.66$ & $7.99\times 10^{-1}$ & $1.10$ & $2.50\times 10^3$ \\
        \hline
        $1.25\times 10^{-2}$ & $15.26$ & $3.11$ & $7.39\times 10^{-3}$ & $5.05$ & $1.47\times 10^{-2}$ & $5.77$ & $1.53\times 10^{3}$ \\
        \hline
        $6.25\times 10^{-3}$ & $16.39$ & $7.16$ & $2.11\times 10^{-3}$ & $1.80$ & $5.14\times 10^{-3}$ & $1.51$ & $6.62\times 10^{3}$ \\
        \hline
   
    \end{tabular}
    \caption{Taylor--Green test with periodic b.c., $\mathbb{P}_2-\mathbb{P}_1$  with cubic interpolation for the SL method.}
    \label{tab:re1000_per_p2_p1_cub}
\end{table}

\begin{table}[!ht]
    \centering
    \begin{tabular}{|c|c|c|c|c|c|c|c|}
    \hline
       \multicolumn{8}{|c|}{$\Delta t = \Delta x$}\\
       \hline 
       $\Delta x$ & $C$ & $C_{par}$ & $E_2$ & $p_2$ & $E_\infty$ & $p_\infty$ & clock time $[s]$ \\
       \hline
        $5.00\times 10^{-2}$ & $2.46$ & $0.12$ & $5.67\times 10^{-2}$ & $-$ & $8.72\times 10^{-2}$ & $-$ & $4.62\times 10^2$  \\
        \hline
        $2.50\times 10^{-2}$ & $2.57$ & $0.26$ & $3.45\times 10^{-2}$ & $0.72$ & $6.10\times 10^{-2}$ & $0.52$ & $5.71\times 10^{3}$ \\
        \hline
        $1.25\times 10^{-2}$ & $2.54$ & $0.52$ & $1.61\times 10^{-2}$ & $1.10$ & $3.93\times 10^{-2}$ & $0.64$ & $3.72\times 10^{4}$  \\
        \hline
        $6.25\times 10^{-3}$ & $2.73$ & $1.19$ & $8.38\times 10^{-3}$ & $0.94$ & $1.84\times 10^{-3}$ & $1.10$ & $1.82\times 10^{5}$ \\
        \hline
       \multicolumn{8}{|c|}{$\Delta t = 2\Delta x$}\\
       \hline
       $\Delta x$ & $C$ & $C_{par}$ & $E_2$ & $p_2$ & $E_\infty$ & $p_\infty$ & clock time $[s]$ \\
       \hline
        $5.00\times 10^{-2}$ & $4.93$ & $0.24$ & $2.43\times 10^{-1}$ & $-$ & $4.29\times 10^{-1}$  & $-$ & $2.44\times 10^2$\\
        \hline
        $2.50\times 10^{-2}$ & $5.13$ & $0.53$ & $9.45\times 10^{-2}$ & $1.36$ & $1.42\times 10^{-1}$ & $1.60$ & $2.88\times 10^{3}$ \\
        \hline
        $1.25\times 10^{-2}$ & $5.09$ & $1.04$ & $4.59\times 10^{-2}$ & $1.04$ & $7.88\times 10^{-2}$ & $0.85$ & $2.34\times 10^{4}$ \\
        \hline
        $6.25\times 10^{-3}$ & $5.46$ & $2.39$ & $1.91\times 10^{-2}$ & $1.26$ & $3.24\times 10^{-2}$ & $1.28$ & $8.63\times 10^{4}$ \\
        \hline
\end{tabular}
    \caption{Taylor--Green test with Dirichlet b.c., $\mathbb{P}_1-\mathbb{P}_1$ with cubic interpolation for the SL method.}
    \label{tab:re1000_dx_P1_dbc_cubic}
    \end{table}

\begin{table}[!ht]
    \centering
    \begin{tabular}{|c|c|c|c|c|c|c|c|}
    \hline
       \multicolumn{8}{|c|}{$\Delta t = \Delta x$}\\
       \hline 
       $\Delta x$ & $C$ & $C_{par}$ & $E_2$ & $p_2$ & $E_\infty$ & $p_\infty$ & clock time $[s]$ \\
       \hline
        $5.00\times 10^{-2}$ & $2.46$ & $0.12$ & $2.87\times 10^{-2}$ & $-$ & $5.56\times 10^{-2}$ & $-$ & $9.66$  \\
        \hline
        $2.50\times 10^{-2}$ & $2.57$ & $0.26$ & $6.19\times 10^{-3}$ & $2.21$ & $1.10\times 10^{-2}$ & $2.34$ & $3.38\times 10^{1}$ \\
        \hline
        $1.25\times 10^{-2}$ & $2.54$ & $0.52$ & $3.36\times 10^{-3}$ & $0.88$ & $8.32\times 10^{-3}$ & $0.40$ & $3.03\times 10^{2}$  \\
        \hline
        $6.25\times 10^{-3}$ & $2.73$ & $1.19$ & $1.12\times 10^{-3}$ & $1.58$ & $2.62\times 10^{-3}$ & $1.67$ & $6.02\times 10^{3}$ \\
        \hline
       \multicolumn{8}{|c|}{$\Delta t = 2\Delta x$}\\
       \hline
       $\Delta x$ & $C$ & $C_{par}$ & $E_2$ & $p_2$ & $E_\infty$ & $p_\infty$ & clock time $[s]$ \\
       \hline
        $5.00\times 10^{-2}$ & $4.93$ & $0.24$ & $1.84\times 10^{-1}$ & $-$ & $4.58\times 10^{-1}$  & $-$ & $2.09\times 10^1$\\
        \hline
        $2.50\times 10^{-2}$ & $5.13$ & $0.53$ & $8.46\times 10^{-3}$ & $4.44$ & $1.82\times 10^{-2}$ & $4.65$ & $1.05\times 10^{2}$ \\
        \hline
        $1.25\times 10^{-2}$ & $5.09$ & $1.04$ & $2.83\times 10^{-3}$ & $1.58$ & $7.01\times 10^{-3}$ & $1.38$ & $3.81\times 10^{2}$ \\
        \hline
        $6.25\times 10^{-3}$ & $5.46$ & $2.39$ & $8.26\times 10^{-4}$ & $1.78$ & $1.95\times 10^{-3}$ & $1.85$ & $2.58\times 10^{3}$ \\
        \hline
\end{tabular}
    \caption{Taylor--Green test with Dirichlet b.c., $\mathbb{P}_2-\mathbb{P}_1$ with quadratic interpolation for the SL method.}
    \label{tab:re1000_dx_P2_dbc}
\end{table}

\pagebreak

\begin{table}[!htb]
    \centering
    \begin{tabular}{|c|c|c|c|c|c|c|c|}
    \hline
       \multicolumn{8}{|c|}{$\Delta t = \Delta x$}\\
       \hline 
       $\Delta x$ & $C$ & $C_{par}$ & $E_2$ & $p_2$ & $E_\infty$ & $p_\infty$ & clock time $[s]$ \\
       \hline
        $5.00\times 10^{-2}$ & $2.46$ & $0.12$ & $3.32\times 10^{-2}$ & $-$ & $6.54\times 10^{-2}$ & $-$ & $8.18\times 10^2$  \\
        \hline
        $2.50\times 10^{-2}$ & $2.57$ & $0.26$ & $1.01\times 10^{-2}$ & $1.71$ & $1.75\times 10^{-2}$ & $1.90$ & $1.34\times 10^{3}$ \\
        \hline
        $1.25\times 10^{-2}$ & $2.54$ & $0.52$ & $1.90\times 10^{-3}$ & $2.41$ & $3.79\times 10^{-3}$ & $2.21$ & $2.79\times 10^{3}$  \\
        \hline
        $6.25\times 10^{-3}$ & $2.73$ & $1.19$ & $1.22\times 10^{-3}$ & $0.64$ & $1.84\times 10^{-3}$ & $1.04$ & $2.65\times 10^{4}$ \\
        \hline
       \multicolumn{8}{|c|}{$\Delta t = 2\Delta x$}\\
       \hline
       $\Delta x$ & $C$ & $C_{par}$ & $E_2$ & $p_2$ & $E_\infty$ & $p_\infty$ & clock time $[s]$ \\
       \hline
        $5.00\times 10^{-2}$ & $4.93$ & $0.24$ & $7.85\times 10^{-2}$ & $-$ & $1.78\times 10^{-1}$  & $-$ & $7.20\times 10^2$\\
        \hline
        $2.50\times 10^{-2}$ & $5.13$ & $0.53$ & $8.74\times 10^{-3}$ & $3.17$ & $2.20\times 10^{-2}$ & $3.01$ & $4.67\times 10^{3}$ \\
        \hline
        $1.25\times 10^{-2}$ & $5.09$ & $1.04$ & $2.57\times 10^{-3}$ & $1.77$ & $5.98\times 10^{-3}$ & $1.88$ & $2.03\times 10^{4}$ \\
        \hline
        $6.25\times 10^{-3}$ & $5.46$ & $2.39$ & $7.58\times 10^{-4}$ & $1.76$ & $1.87\times 10^{-3}$ & $1.68$ & $1.13\times 10^{5}$ \\
        \hline
\end{tabular}
    \caption{Taylor--Green test with Dirichlet b.c., $\mathbb{P}_2-\mathbb{P}_1$ with cubic interpolation for the SL method.}
    \label{tab:re1000_dx_P2_dbc_cubic}
\end{table}

\pagebreak

\bibliographystyle{plain}

\bibliography{ns_slag}

\end{document}